\documentclass[10pt,twoside]{article}

\usepackage[T1]{fontenc}
\usepackage[utf8]{inputenc}
\usepackage{lmodern}
\usepackage{microtype}
\usepackage[a4paper,margin=27mm,headheight=14pt]{geometry}
\usepackage{amsmath,amssymb,amsthm,mathtools}
\usepackage{mathrsfs}
\usepackage{booktabs}
\usepackage{graphicx}
\usepackage{tikz}
\usetikzlibrary{decorations.markings}
\usepackage{pgfplots}
\usepgfplotslibrary{groupplots}
\pgfplotsset{compat=1.17}
\usepackage{enumitem}
\usepackage{xurl}
\usepackage{fancyhdr}
\usepgfplotslibrary{fillbetween}

\usepackage{xcolor}
\usepackage{tocloft}

\cftsetindents{section}{0pt}{2em}
\cftsetindents{subsection}{0pt}{2.8em}
\usepackage[colorlinks=true,linkcolor=blue,citecolor=blue,urlcolor=blue]{hyperref}

\fancypagestyle{plain}{%
  \fancyhf{}
  \fancyfoot[C]{\small\thepage}

}

\setlist{nosep}
\allowdisplaybreaks

\theoremstyle{plain}
\newtheorem{theorem}{Theorem}[section]
\newtheorem{proposition}[theorem]{Proposition}
\newtheorem{lemma}[theorem]{Lemma}
\newtheorem{corollary}[theorem]{Corollary}

\theoremstyle{definition}
\newtheorem{conjecture}[theorem]{Conjecture}

\newtheorem{question}[theorem]{Question}

\theoremstyle{remark}
\newtheorem{remark}[theorem]{Remark}

\DeclareMathOperator{\Area}{Area}
\DeclareMathOperator{\arccosh}{arccosh}

\DeclareMathOperator{\sys}{sys}

\newcommand{\A}{\mathcal A}
\newcommand{\B}{\mathcal B}
\newcommand{\R}{\mathbb R}
\newcommand{\Z}{\mathbb Z}
\newcommand{\Xmod}{X_{\mathrm{mod}}}

\title{The torus with asymptotically the fewest
simple closed geodesics}
\author{Phuc Thinh Dang, Trong Toan Dao, Nhat Minh Doan}
\date{}
\begin{document}
\maketitle
\thispagestyle{plain}

\begingroup
\renewcommand{\thefootnote}{}
\begin{NoHyper}
\end{NoHyper}
\endgroup

\begin{abstract}
We prove that the modular torus uniquely minimizes the area of the
stable-norm unit ball among complete finite-area hyperbolic
once-punctured tori, resolving the McShane--Rivin area conjecture.
Consequently, it has fewer simple closed geodesics of length at most $L$
than any fixed nonmodular torus for all sufficiently large $L$.
We also discuss further questions concerning the dual norm ball,
the Mahler product, and their connections to counting problems.
\end{abstract}

\setcounter{tocdepth}{1}
\begingroup
\setlength{\parskip}{0pt}
\hypersetup{linkcolor=blue,linktoc=section}
\tableofcontents
\endgroup

\section{Introduction}
The stable norm belongs to the theory of geometric norms on
homology developed by Federer and Gromov
\cite{Federer1974}, \cite{Gromov1983}.
It is defined as the infimum mass of real cycles
representing a given homology class.
In degree one, for a Riemannian manifold $X$ and
$h\in H_1(X;\R)$, it takes the form
$$
\|h\|_X=\inf\left\{
\sum_i |a_i|\ell_X(\gamma_i):
h=\sum_i a_i[\gamma_i]
\right\},
$$
where the infimum is taken over finite collections of oriented
closed rectifiable curves $\gamma_i$ and real coefficients $a_i$.
This defines a norm when $X$ is compact, but may only define
a seminorm when $X$ is noncompact.

Let $S=S_{1,1}$ be a once-punctured torus and let $X$ be a
complete finite-area hyperbolic structure on $S$.
McShane and Rivin showed that the length of the shortest
multicurve representing an integral homology class extends
by homogeneity and continuity to a norm on $H_1(S;\R)$
\cite{McShaneRivinNorm}.
The triangle inequality shows that this norm coincides with
the stable norm $\|\cdot\|_X$.
In particular, for each nonzero primitive integral class $h$,
$\|h\|_X$ is the length of the unique oriented simple closed
geodesic representing $h$. The classes $h$ and $-h$ correspond
to the two orientations of the same geodesic.

Choosing an integral homology basis, we identify
$H_1(S;\Z)$ with $\Z^2$ and $H_1(S;\R)$ with $\R^2$. We define
$$
\B_X=\{w\in\R^2:\|w\|_X\leq1\},
\quad \A(X)=\Area(\B_X),
$$
where $\Area$ denotes the usual Euclidean area. Since changes
of integral homology basis have determinant $\pm1$ and
isometries preserve the stable norm and the integral homology
lattice, the \emph{McShane--Rivin function} $\A$ is well-defined on the moduli space.

By counting primitive lattice points in each dilated norm ball $L\B_X$,
McShane and Rivin obtained an asymptotic formula for the
number of simple closed geodesics \cite[Theorem~4.1]{McShaneRivinTori}.
In particular, writing $N_X(L)$ for the number of unoriented simple closed
geodesics of length at most $L$, they show that
\begin{equation}\label{eq:Counting}
N_X(L)=\frac{3}{\pi^2}\A(X)L^2+O_X(L\log L).
\end{equation}
For the modular torus $\Xmod$, symmetries and the trace-length
relation connect this counting problem to Zagier's count of Markoff triples
\cite{Zagier1982}, and Risager recently improved the error term in
\eqref{eq:Counting} to $o(L)$ \cite{Risager2026} answering a question of Zagier. For the leading term,
McShane and Rivin conjectured that $\A$ is minimized at $\Xmod$
\cite[Conjecture~3.4]{McShaneRivinTori}.
In his lecture \cite{Bonahon2018}, Bonahon presented
numerical evidence for this conjecture, obtained in joint work
with Enriquez using shear coordinates. 

Thurston's theory of measured laminations provides a natural
setting for extending the counting problem to surfaces of
higher complexity. The hyperbolic length function extends
by homogeneity and continuity to the space $\mathcal{ML}_{g,n}$
of compactly supported measured laminations
\cite{ThurstonMinimalStretch}.
Using this framework, Mirzakhani \cite{MirzakhaniGrowth} extended the counting theorem
of McShane and Rivin to complete finite-area hyperbolic surfaces
of genus $g$ with $n$ cusps.
She showed that
$$
N_X(L)\sim c_{g,n}m(X)L^{6g-6+2n},
$$
where $c_{g,n}>0$ depends only on the topological type
and $m(X)$, now called the \emph{Mirzakhani function}, is the
Thurston measure of the unit ball
$\{\lambda\in\mathcal{ML}_{g,n}:\ell_X(\lambda)\leq1\}$. For a more unified framework using geodesic currents \cite{Bonahon1988}, see \cite{ErlandssonSoutoBook}.

With the integral multicurve lattice normalization on a once-punctured torus, the Mirzakhani function equals half of the McShane--Rivin function, since each nonzero integral
multicurve corresponds to two opposite homology classes
\cite{MirzakhaniGrowth}.
Continuity and properness ensure that a minimum exists on each
moduli space, but do not identify the minimizing surfaces
\cite[Proposition~3.2 and Theorem~3.3]{MirzakhaniGrowth}.
Arana-Herrera and Athreya refined the estimates near degeneration
and proved square-integrability for Weil--Petersson measure
\cite{AranaHerreraAthreya}. The Weil--Petersson integral of this function is also related to Masur--Veech
volumes through work of Mirzakhani \cite{MirzakhaniEarthquake}
and explicit formulas of Delecroix, Goujard, Zograf, and Zorich
\cite{DelecroixGoujardZografZorich}. 

The function also appears in other counting problems.
For closed surfaces, Rafi and Souto give counting formulas for
mapping class group orbits of filling geodesic currents and for
mapping classes counted using the Thurston metric
\cite{RafiSouto}.
Aougab and Athreya obtain analogous formulas for harmonic
representatives of a fixed weighted triangulation under the
mapping class group, counted by weighted length
\cite[Theorem~1.2]{AougabAthreya}.
For two closed hyperbolic surfaces of the same genus $g\geq2$,
Lowe, Marques, and Neves showed that the leading coefficient
for counting $\pi_1$-injective minimal Lagrangian immersions
of genus $g$ into their product by area is proportional
to the product of their Mirzakhani functions
\cite[Corollary~1.5]{LoweMarquesNeves}. These connections motivate the broader question suggested in
Parlier's survey \cite{ParlierSurvey}: which surfaces minimize
the Mirzakhani function for each topological type? In Section~\ref{sec:Further}, we discuss related questions
about other geometric invariants.

\subsection{Main results}
We prove the McShane--Rivin conjecture, including uniqueness. The symmetry of the modular torus plays an important role in our proof
and may also guide the search for minimizers in higher complexity.

\begin{theorem}
\label{thm:global-area}
Every complete finite-area hyperbolic once-punctured torus $X$ satisfies
$$
\A(\Xmod) \le \A(X),
$$
with equality exactly when $X$ and $\Xmod$ are isometric.
Consequently, if $X$ is not isometric to $\Xmod$, then by \eqref{eq:Counting} $$N_{\Xmod}(L)<N_X(L)$$ for all sufficiently large $L$,
with the threshold depending on $X$.
\end{theorem}

The minimum of $\A$ has consequences for several counting problems.
In each case below, the leading coefficient is a positive constant
independent of $X$ times $\A(X)$, and hence is uniquely minimized
by the modular torus.
\begin{itemize}
\item
Closed geodesics in each fixed mapping class group orbit of a
nontrivial, nonperipheral closed curve, including curves with
self-intersections \cite{ErlandssonSouto,MirzakhaniOrbits}.
This also applies to primitive closed geodesics with at most
$k$ self-intersections, for fixed $k\geq0$, since only finitely
many orbits occur. See \cite{ErlandssonSoutoBook} for a detailed account.

\item
Essential geodesic arcs from cusp to cusp, and nonempty
finite collections of such arcs, in a fixed mapping class
group orbit, see \cite{Bell}, \cite{Trin}.
We measure the length of each arc between its first and last
intersections with a horocycle of fixed sufficiently small
length about each cusp. For example, ideal triangulations
are counted by the sum of their three truncated edge lengths.

\item
Conjugacy classes of finitely generated, noncyclic, infinite-index
subgroups of $\pi_1(S)$ in a fixed mapping class group orbit
\cite{Sasaki}.
The length assigned to a subgroup is half the total length
of the geodesic boundary of its convex core in the corresponding
covering surface.
\end{itemize}

The minimum also transfers to four-punctured spheres.
A classical correspondence pairs once-punctured tori with
four-punctured spheres, uniquely up to isometry
(see \cite{HuTan}).
Their simple closed geodesics correspond bijectively,
with lengths doubled on the sphere, so
$$
N_Y(L)=N_X(L/2).
$$
The four-punctured sphere $Y_*$ corresponding to $\Xmod$ therefore uniquely
minimizes the Mirzakhani function among four-punctured spheres.
Its leading simple-geodesic counting coefficient is one quarter
of that of $\Xmod$. Together with Mirzakhani's growth theorem \cite{MirzakhaniGrowth},
this gives the following comparison across topological types.

\begin{corollary}
\label{cor:fewest-simple-geodesics}
For every complete finite-area hyperbolic surface $Z$ without
boundary that is isometric to neither $Y_*$ nor the hyperbolic thrice-punctured sphere,
$$
N_{Y_*}(L)<N_Z(L)
$$
for all sufficiently large $L$, with the threshold depending
on $Z$.
\end{corollary}

Write $s_X=\sys(X)$ for the length of a shortest essential
simple closed geodesic on a hyperbolic surface $X$. Corollary \ref{cor:fewest-simple-geodesics} indicates that $Y_*$ asymptotically has the fewest simple closed geodesics
among complete finite-area hyperbolic surfaces without boundary,
except for the thrice-punctured sphere, which has none.
The assumption that the surfaces have no boundary is essential.
Indeed, the systole of a one-holed torus can be arbitrarily
large \cite{Schmutz}, while Minkowski's convex-body theorem
\cite[Theorem~II, p.~71]{Cassels} gives
$\A(X)\leq4/s_X^2$.

\subsection{Proof strategy}
\label{sec:Strategy}
\begin{figure}[ht]
\centering
\begin{minipage}[b]{0.48\textwidth}
\centering
\begin{tikzpicture}[
  x=5.5cm,y=2.9cm,
  line cap=round,line join=round,
  font=\small
]
\def\xleft{2.30}
\def\xswitch{2.82842712474619}
\def\xcut{2.51033801126189}

\def\reducedregion{
  (\xleft,{\xleft/sqrt(\xleft-2)})
  -- plot[domain=\xleft:3,samples=180]
    (\x,{\x/sqrt(\x-2)})
  -- (\xswitch,\xswitch)
  -- plot[domain=\xswitch:\xleft,samples=180]
    (\x,{2*\x/sqrt(\x*\x-4)})
  -- cycle
}

\begin{scope}
  \clip \reducedregion;
  \fill[black!25] (2.2,2.7) rectangle (3.2,4.4);
  \fill[black!8] (2.2,2.7) rectangle (\xcut,4.4);
\end{scope}

\draw[thick,domain=\xleft:3,samples=180]
  plot (\x,{\x/sqrt(\x-2)});
\draw[thick] (\xswitch,\xswitch)--(3,3);
\draw[thick,domain=\xleft:\xswitch,samples=180]
  plot (\x,{2*\x/sqrt(\x*\x-4)});

\draw[dashed]
  (\xcut,{2*\xcut/sqrt(\xcut*\xcut-4)})
  -- (\xcut,{\xcut/sqrt(\xcut-2)});
\node[anchor=west] at (2.61,3.53) {$\operatorname{sys}(X)=7/5$};
\draw[thin] (2.60,3.50)
  -- (\xcut,{\xcut/sqrt(\xcut-2)});

\draw[->] (2.24,2.73)--(3.19,2.73) node[right] {$x$};
\draw[->] (2.24,2.73)--(2.24,4.36) node[above] {$y$};
\draw (\xswitch,2.715)--(\xswitch,2.745);
\node[below] at (\xswitch,2.715) {$2\sqrt2$};
\foreach \tick in {2.5,3}{
  \draw (\tick,2.715)--(\tick,2.745);
  \node[below] at (\tick,2.715) {$\tick$};
}
\foreach \tick in {3,3.5,4}{
  \draw (2.225,\tick)--(2.255,\tick);
  \node[left] at (2.225,\tick) {$\tick$};
}

\fill (3,3) circle[radius=0.8pt];
\node[anchor=west,inner sep=2pt] at (3.015,2.975) {$(3,3)$};
\end{tikzpicture}
\par\small (a)
\end{minipage}%
\hfill
\begin{minipage}[b]{0.48\textwidth}
\centering
\begin{tikzpicture}[scale=4.4,font=\small]

\def\fareyplot{
(0.519522,0.000000)
(0.536938,0.089490)
(0.540555,0.108111)
(0.546015,0.136504)
(0.554821,0.184940)
(0.559813,0.223925)
(0.567296,0.283648)
(0.559813,0.335888)
(0.554821,0.369881)
(0.546015,0.409511)
(0.540555,0.432444)
(0.536938,0.447449)
(0.519522,0.519522)
(0.447449,0.536938)
(0.432444,0.540555)
(0.409511,0.546015)
(0.369881,0.554821)
(0.335888,0.559813)
(0.283648,0.567296)
(0.223925,0.559813)
(0.184940,0.554821)
(0.136504,0.546015)
(0.108111,0.540555)
(0.089490,0.536938)
(0.000000,0.519522)
(-0.089490,0.447449)
(-0.108111,0.432444)
(-0.136504,0.409511)
(-0.184940,0.369881)
(-0.223925,0.335888)
(-0.283648,0.283648)
(-0.335888,0.223925)
(-0.369881,0.184940)
(-0.409511,0.136504)
(-0.432444,0.108111)
(-0.447449,0.089490)
(-0.519522,0.000000)
}

\draw[line width=0.7pt] plot coordinates {\fareyplot};
\begin{scope}[rotate=180]
\draw[line width=0.7pt] plot coordinates {\fareyplot};
\end{scope}

\foreach \x/\y in {
0.519522/0.000000,
0.536938/0.089490,
0.540555/0.108111,
0.546015/0.136504,
0.554821/0.184940,
0.559813/0.223925,
0.567296/0.283648,
0.559813/0.335888,
0.554821/0.369881,
0.546015/0.409511,
0.540555/0.432444,
0.536938/0.447449,
0.519522/0.519522,
0.447449/0.536938,
0.432444/0.540555,
0.409511/0.546015,
0.369881/0.554821,
0.335888/0.559813,
0.283648/0.567296,
0.223925/0.559813,
0.184940/0.554821,
0.136504/0.546015,
0.108111/0.540555,
0.089490/0.536938,
0.000000/0.519522,
-0.089490/0.447449,
-0.108111/0.432444,
-0.136504/0.409511,
-0.184940/0.369881,
-0.223925/0.335888,
-0.283648/0.283648,
-0.335888/0.223925,
-0.369881/0.184940,
-0.409511/0.136504,
-0.432444/0.108111,
-0.447449/0.089490,
-0.519522/0.000000
}
{
\fill (\x,\y) circle (0.32pt);
}
\begin{scope}[rotate=180]
\foreach \x/\y in {
0.519522/0.000000,
0.536938/0.089490,
0.540555/0.108111,
0.546015/0.136504,
0.554821/0.184940,
0.559813/0.223925,
0.567296/0.283648,
0.559813/0.335888,
0.554821/0.369881,
0.546015/0.409511,
0.540555/0.432444,
0.536938/0.447449,
0.519522/0.519522,
0.447449/0.536938,
0.432444/0.540555,
0.409511/0.546015,
0.369881/0.554821,
0.335888/0.559813,
0.283648/0.567296,
0.223925/0.559813,
0.184940/0.554821,
0.136504/0.546015,
0.108111/0.540555,
0.089490/0.536938,
0.000000/0.519522,
-0.089490/0.447449,
-0.108111/0.432444,
-0.136504/0.409511,
-0.184940/0.369881,
-0.223925/0.335888,
-0.283648/0.283648,
-0.335888/0.223925,
-0.369881/0.184940,
-0.409511/0.136504,
-0.432444/0.108111,
-0.447449/0.089490,
-0.519522/0.000000
}
{
\fill (\x,\y) circle (0.32pt);
}
\end{scope}

\draw[dashed]
(0,0)--(0.519522,0)
(0,0)--(0.519522,0.519522)
(0,0)--(0,0.519522)
(0,0)--(-0.519522,0);

\fill (0.519522,0) circle (0.65pt);
\fill (0.519522,0.519522) circle (0.65pt);
\fill (0,0.519522) circle (0.65pt);
\fill (-0.519522,0) circle (0.65pt);

\node[below right] at (0.519522,0) {$\alpha$};
\node[above right] at (0.519522,0.519522) {$\alpha+\beta$};
\node[above left] at (0,0.519522) {$\beta$};
\node[above left] at (-0.519522,0) {$-\alpha$};

\end{tikzpicture}
\par\small (b)
\end{minipage}
\caption{(a) Reduced trace coordinates. The dashed line marks
$\sys(X)=7/5$, and the cusp has $y\to+\infty$ as $x\to2^+$.
(b) The Farey polygon $P_6(\Xmod)$ used in the area comparison
for $\sys(X)\geq7/5$.}
\label{fig:area-comparison}
\end{figure}
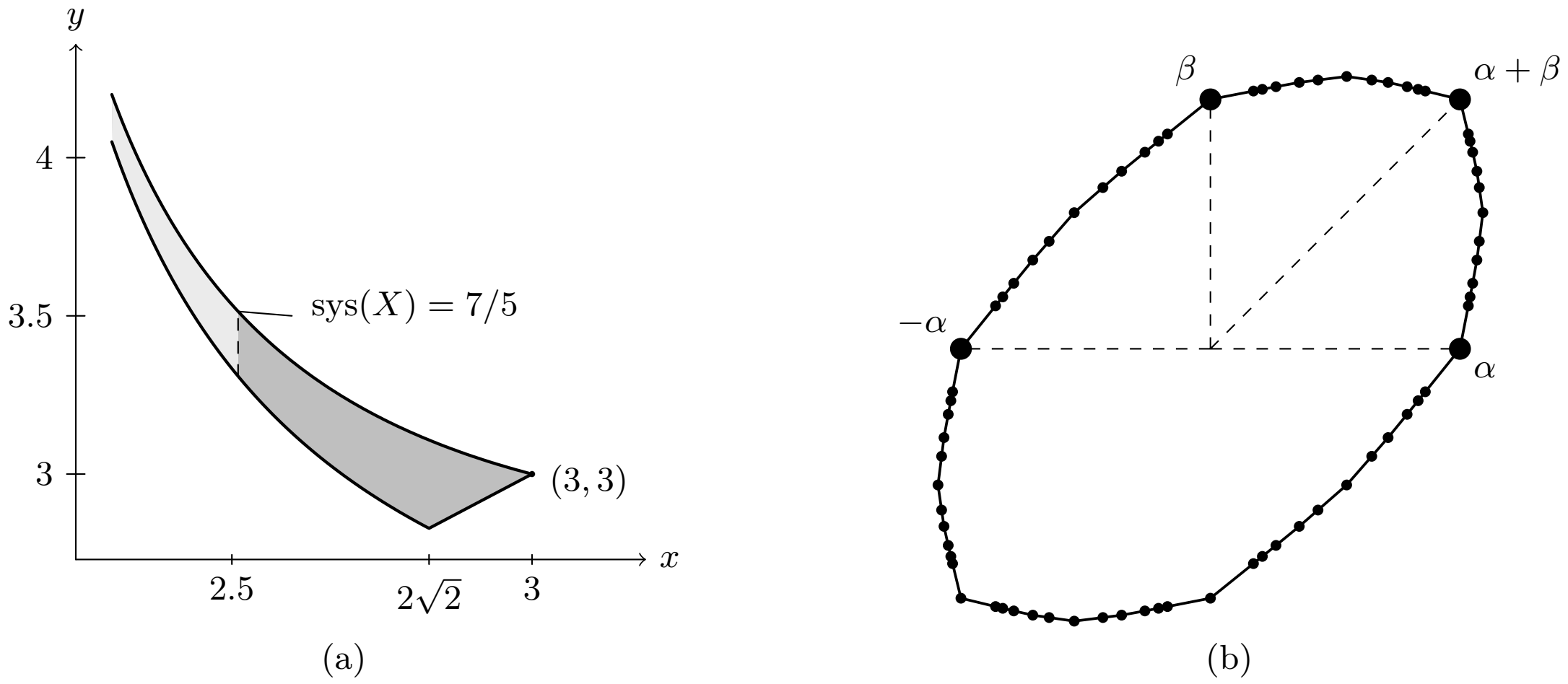

The idea is to approximate the stable-norm unit ball by a
finite Farey polygon. We begin by choosing a suitable homology
basis. Recall that the trace of a geodesic of length $\ell$
is $2\cosh(\ell/2)$. By Proposition~\ref{prop:markoff-reduction},
for each torus $X$ we can choose an ordered integral homology
basis $(\alpha,\beta)$ such that the traces $(x,y,z)$ of
$\alpha,\beta,\alpha+\beta$ satisfy
\begin{equation}\label{eq:Reduceness}
x^2+y^2+z^2=xyz
\text{ and }
2<x\leq y\leq z\leq\frac{xy}{2}.
\end{equation}
Such a triple is called \emph{reduced}.
For each surface $X$, we make this choice of basis and keep it fixed when studying variations of the hyperbolic structure.
The region of reduced triples in $(x,y)$ coordinates is
shown in Figure~\ref{fig:area-comparison}(a). To measure how far the reduced triple is from the modular
triple $(3,3,3)$, set
\begin{equation}\label{eq:p_2}
p_2=\frac13\left(
\log^2\frac{x}{y}+\log^2\frac{y}{z}+\log^2\frac{z}{x}\right).
\end{equation}
This quantity vanishes exactly at the modular torus and
will be used to estimate the area gap.

In each of the three sectors between consecutive
classes
$$
\alpha,\qquad \alpha+\beta,\qquad \beta,\qquad -\alpha,
$$
write $w=pu_0+qv_0$, where $u_0,v_0$ are the sector endpoints and $p,q\geq0$, and
define the \emph{sector height} by $h(w)=p+q$.
Let $P_6(X)$ be the centrally symmetric inscribed polygon whose vertices
are the normalized primitive classes
$
w/\|w\|_X
$
of sector height at most six, together with their negatives
(Figure~\ref{fig:area-comparison}(b) shows the modular example), and set
$$
\A_6(X)=\Area(P_6(X)).
$$
The polygon $P_6$ is small enough for an explicit comparison and
approximates the norm ball closely enough to control the omitted
area $$(\A-\A_6)(X):=\A(X)-\A_6(X).$$ 
Since $P_6(X)\subsetneq\B_X$, the omitted area
$(\A-\A_6)(X)$ is positive. The following simple identity allows us to study the polygon area and the omitted
area separately.
\begin{equation}
\label{eq:area-comparison-split}
\A(X)-\A(\Xmod)
=\bigl[\A_6(X)-\A_6(\Xmod)\bigr]
+\bigl[(\A-\A_6)(X)-(\A-\A_6)(\Xmod)\bigr].
\end{equation}
 We divide the proof into two cases
(Figure~\ref{fig:area-comparison}(a)).

\begin{itemize}
\item
If $\sys(X)\geq7/5$ and $X$ is not the modular torus, then the idea is to show that the polygon
area increases by more than the omitted area can decrease.
This comparison relies on the symmetry of the modular torus.
By Lemma~\ref{lem:symmetry-at-modular}, cyclic symmetry forces
the linear terms of both $\A_6$ and $\A-\A_6$ to vanish
at the modular point. Combining explicit Taylor coefficients with a mean-square
bound for the complex extension of $\A_6$ on a circle,
we show that the polygon area increases by more than
$19p_2/1000$ for every nonmodular torus in this region.
On the other hand, convexity estimates show that the
omitted area can decrease by at most $p_2/2000$
(Proposition~\ref{prop:omitted-area-comparison}).
Together with \eqref{eq:area-comparison-split}, these bounds give:
$$
\A(X)-\A(\Xmod)>\frac{37}{2000}p_2.
$$

\item
If $\sys(X)<7/5$, we instead construct an inscribed polygon
using curves obtained by twisting about a systole.
The area of this polygon alone exceeds that of the modular
norm ball by more than $0.001$, giving
\eqref{eq:short-systole-comparison}:
$$
\A(X)-\A(\Xmod)>0.001.
$$
\end{itemize}
These two comparisons prove Theorem~\ref{thm:global-area}.

\paragraph{Organization of the paper.}
Section~\ref{sec:coordinates} introduces trace coordinates,
the Farey area expansion, and symmetry at the modular point.
Section~\ref{sec:shared-estimates} develops the estimates
needed for the area comparisons in
Sections~\ref{sec:large-systole} and~\ref{sec:short-systole}.
Section~\ref{sec:completion} completes the proof of the main theorem.
Section~\ref{sec:Further} discusses further consequences and questions.
The appendix provides the numerical verifications.

\paragraph{Acknowledgements.}
We thank Greg McShane and Igor Rivin for their influential work.
The key ideas of subdividing the reduced region and estimating
area changes along lines through the modular point
(Sections~\ref{sec:shared-estimates} and
\ref{sec:large-systole}) arose in part from discussions
with Ser Peow Tan during the last-named author's visit to the
National University of Singapore in May 2026.
The last-named author thanks him for these helpful discussions
and for encouraging us to pursue the conjecture.
The background and some estimates are influenced by the recent work of the last-named author with Xiaobin Li and Van Nguyen
\cite{DLN}. The second-named author is supported by the NUS
President's Graduate Fellowship.

\paragraph{Declaration of AI use.}
We used ChatGPT (OpenAI) to assist with technical estimates,
numerical experiments, and visualization, as well as at
various stages of writing to unify and simplify some arguments and
estimates. We carefully worked through its output and
rewrote the arguments to bring out the main ideas and explain
the geometry behind the calculations.
We take full responsibility for the final manuscript.

\section{Preliminaries}
\label{sec:coordinates}

In this section, we recall trace coordinates and Markoff reduction,
derive an area formula using Farey subdivision, and study the
first derivatives of the area functions at the modular point.

\subsection{Trace coordinates and reduction}

Recall that oriented essential simple closed curves on the
once-punctured torus $S$, up to isotopy, correspond bijectively
to nonzero primitive classes in $H_1(S;\Z)$.
Two primitive classes $u,v$ are called Farey neighbors if their
algebraic intersection number is $\pm1$. Fix a complete finite-area hyperbolic structure $X$ on $S$ and let $\|\cdot\|_X$ be the corresponding stable norm on
$H_1(S;\R)$. For a primitive class $u$, its trace $x_u$ is defined by
$$
x_u=2\cosh\frac{\|u\|_X}{2}.
$$
For every pair of Farey neighbors $u,v$, the traces
$x_u,x_v,x_{u+v}$ satisfy the Markoff equation
\begin{equation}
\label{eq:markoff}
x_u^2+x_v^2+x_{u+v}^2=x_ux_vx_{u+v},
\end{equation}
and the two traces across the corresponding Farey edge satisfy
\begin{equation}
\label{eq:vieta}
x_{u+v}+x_{u-v}=x_ux_v,
\end{equation}
see \cite{Bowditch}. Thus crossing the edge (see Figure \ref{fig:farey-local}) replaces the Farey triangle
$(u,v,u-v)$ by $(u,v,u+v)$ and induces the Vieta move
$$
x_{u-v}\longmapsto x_ux_v-x_{u-v}=x_{u+v}.
$$

The positive solutions of the Markoff equation give the usual trace
coordinates for marked complete hyperbolic punctured tori, see
\cite[Theorem~4.1.2 and Section~4.4]{GoldmanTrace}. We call a solution
$(x,y,z)\in(2,\infty)^3$ a \emph{Markoff triple}.
For $(x,y,z)=(x_u,x_v,x_{u+v})$, replacing the ordered basis
$(u,v)$ by $(v,-u-v)$ gives the three classes $v,-u-v,-u$.
Since $x_{-w}=x_w$, this change induces the cyclic permutation
\begin{equation}
\label{eq:cyclic-trace-permutation}
\rho(x,y,z)=(y,z,x).
\end{equation}
For fixed $x,y$, solving the Markoff equation $x^2+y^2+z^2=xyz$ for $z$ gives
$$
z_\pm(x,y)
=
\frac{xy\pm\sqrt{\mathscr D(x,y)}}2,$$
where
$$\mathscr D(x,y):=x^2y^2-4x^2-4y^2=
x^2y^2-4xyz+4z^2
=
(xy-2z)^2
\geq0.
$$
Thus the two branches $z_\pm$ are distinct and real analytic wherever
$x,y>2$ and $\mathscr D(x,y)>0$. They coincide exactly on
$\mathscr D=0$, where
$
z_+(x,y)=z_-(x,y)=xy/2.
$
Recall from \eqref{eq:Reduceness} that a Markoff triple $(x,y,z)$ is \emph{reduced} if
$$2<x\leq y\leq z\leq\frac{xy}{2}.$$
Thus, for a
reduced triple,
$
z=z_-(x,y).
$ The existence of a reduced triple follows from the fundamental-domain
description of Wolpert \cite[p.~250]{Wolpert1983}. We include a proof
together with the bounds needed below.
\begin{figure}[t]
\centering
\begin{tikzpicture}[scale=1.05, every node/.style={font=\small}]
  \coordinate (A) at (0,0);
  \coordinate (B) at (2,1.4);
  \coordinate (C) at (2,-1.4);
  \coordinate (D) at (4,0);

  \draw[thick] (A)--(B)--(C)--cycle;
  \draw[thick] (B)--(D)--(C);

  \draw[very thick] (B)--(C);

  \node[left]  at (A) {$u-v$};
  \node[above] at (B) {$u$};
  \node[below] at (C) {$v$};
  \node[right] at (D) {$u+v$};

  \draw[->,>=stealth] (0.8,0) to[bend left=18] (3.2,0);
\end{tikzpicture}
\caption{
Crossing an edge of a Farey triangle induces a Vieta move $x_{u-v}\longmapsto x_ux_v-x_{u-v}=x_{u+v}$.}
\label{fig:farey-local}
\end{figure}
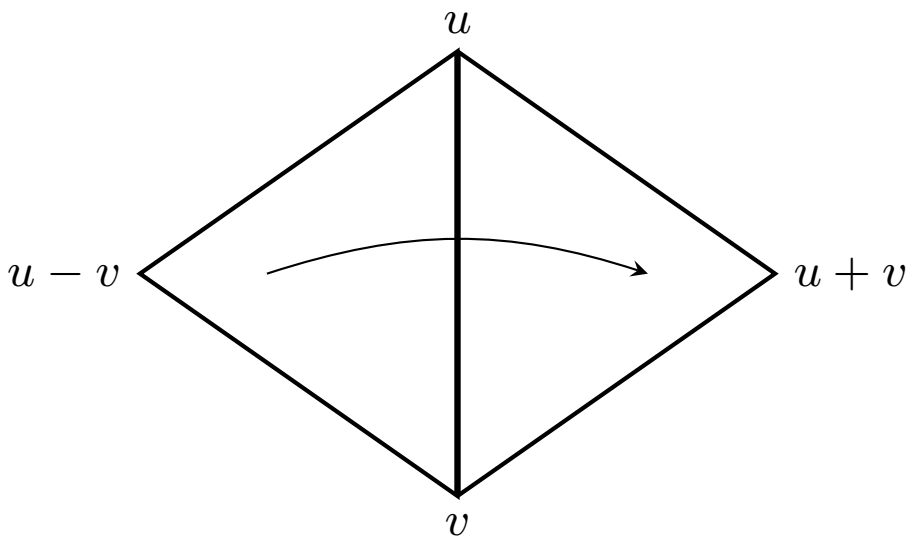
\begin{proposition}[Markoff reduction]
\label{prop:markoff-reduction}
Every Markoff triple is equivalent under permutations and
Vieta moves to a reduced triple. If $(x,y,z)$ is a reduced triple
representing $X$, then
$$
x=2\cosh\frac{\sys(X)}2,
\qquad
x\leq3,
\qquad
y\leq\frac{x}{\sqrt{x-2}}.
$$
\end{proposition}

\begin{proof}
Starting from any Farey triangle, perform a Vieta move whenever
it decreases a trace. This process terminates because $X$ has
only finitely many simple closed geodesics of bounded length. Order the traces of the resulting triangle as $x\leq y\leq z$.
Since replacing $z$ by $xy-z$ cannot decrease the trace,
we have $z\leq xy-z$, so the triple is reduced.

On the other hand, if $(x,y,z)$ is a reduced triple, then every non-reversing path of Vieta moves from $(x,y,z)$ produces a
trace at least as large as $z$. Indeed, it is true for the first three Vieta moves since $\min\{xy-z,yz-x,zx-y\}\ge z$ due to the reduceness \eqref{eq:Reduceness}. Now consider an arbitrary non-reversing path from $(x,y,z)$. At each later step
$
(U,V,W)\longmapsto(U,V,UV-W),
$
one of $U,V$ is the trace produced at the previous step.
Inductively, it is at least as large as $W$, so
$$
UV-W\geq UV-\max(U,V)>\max(U,V),
$$
since $U,V>2$. Thus $x$ is the smallest trace, so
$x=2\cosh(\sys(X)/2)$. Finally, the Markoff equation and the reducedness give
$$
x^2+y^2=z(xy-z)\geq y(xy-y)=(x-1)y^2,
$$
since $t(xy-t)$ is increasing on $(-\infty,xy/2]$ and
$
y\leq z\leq xy/2.
$
Therefore
$
y\leq x/\sqrt{x-2}.
$
It follows that $x\leq3$ since $y\geq x$.
\end{proof}

\subsection{The exact Farey area expansion}
\label{sec:farey-area}

Fix an ordered integral homology basis $(\alpha,\beta)$ on $S$. With a complete finite-area hyperbolic structure $X$ on $S$, we write the trace of the so called \emph{initial Farey
triangle} $(\alpha,\beta,\alpha+\beta)$ as
$$
(x_\alpha,x_\beta,x_{\alpha+\beta})=(x,y,z).
$$
In the introduction (Subsection~\ref{sec:Strategy}), we choose a basis
giving a reduced triple for the area comparisons. However, the construction below
works for any basis.
When varying the hyperbolic structure, we keep the basis fixed.

Every primitive class $w$ in an initial sector $(u_0,v_0)\in \{(\alpha,\alpha+\beta),
(\alpha+\beta,\beta),
(\beta,-\alpha)\}$
can be written uniquely as $w=pu_0+qv_0$ with nonnegative
integers $p,q$. Define its \emph{sector height} by
$$
h(w)=p+q.
$$
Starting from the three initial sector intervals, we recursively
insert $u+v$ between $u$ and $v$, subdividing $(u,v)$ into
$(u,u+v)$ and $(u+v,v)$. We call $u,v$ the \emph{parents}
and $u+v$ their \emph{child}. Since the subdivision proceeds
away from the initial Farey triangle, we call these
\emph{outward Farey insertions}.

Let $\mathscr F$ be the set of all intervals occurring in this
subdivision, including the initial ones.
Heights are always measured relative to the fixed endpoints
$(u_0,v_0)$ of the initial sector containing the interval.
Thus, for every $(u,v)\in\mathscr F$,
$
h(u+v)=h(u)+h(v).
$
Every primitive class in the interior of an initial sector is
inserted exactly once.

For $K\geq1$, let $P_K(X)$ be the centrally symmetric inscribed polygon
whose vertices are the normalized primitive classes
$
w/\|w\|_X
$ of sector height $h(w)\le K$, together with their negatives. We set
$$
\A_K(X)=\Area(P_K(X)).
$$
See Figure~\ref{fig:area-comparison}(b) for an illustration of $P_6(X)$ when $X=\Xmod$. 

\begin{figure}[ht]
\centering
\begin{tikzpicture}[
    scale=1,
    line cap=round,
    line join=round
]

\coordinate (O) at (0,0);
\coordinate (V) at (0.55,2.45);
\coordinate (U) at (5.00,0.35);
\coordinate (W) at (2.75,1.75);

\fill[gray!20] (V)--(W)--(U)--cycle;

\draw[gray!70] (O)--(V);
\draw[gray!70] (O)--(W);
\draw[gray!70] (O)--(U);

\draw[dashed,thick] (V)--(U);
\draw[thick] (V)--(W)--(U);

\node[above left] at (V) {$v/L_v$};
\node[below right] at (U) {$u/L_u$};
\node[above right=3pt] at (W) {$(u+v)/L_{u+v}$};

\end{tikzpicture}
\caption{The area added by one Farey insertion on one side of the norm ball.}
\label{fig:area-correction}
\end{figure}
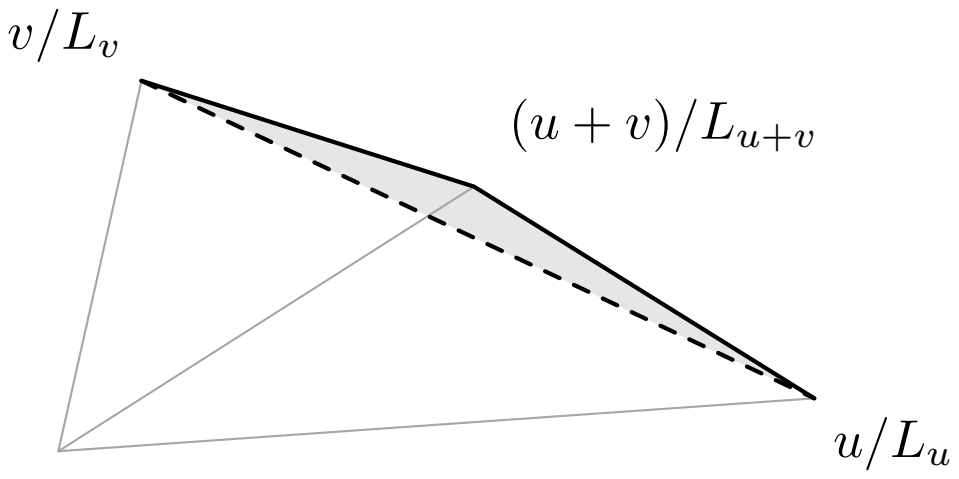

For a primitive class $w$, write
$$
L_w=\|w\|_X=2\arccosh\frac{x_w}{2}.
$$
If $u+v$ is inserted between Farey neighbors $u,v$, then the edge joining
$u/L_u$ to $v/L_v$ is replaced by the two edges through
$(u+v)/L_{u+v}$ (see Figure~\ref{fig:area-correction}). 

Since
$$
|\det(u,v)|=|\det(u,u+v)|=|\det(u+v,v)|=1,
$$
the shaded triangle has area
$$
\frac12\left(
\frac1{L_uL_{u+v}}
+\frac1{L_{u+v}L_v}
-\frac1{L_uL_v}
\right).
$$
Including its antipodal copy, the total area gain is
\begin{equation}
\label{eq:area-gain}
S_X(u,v)
:=
\frac1{L_uL_{u+v}}
+\frac1{L_{u+v}L_v}
-\frac1{L_uL_v}
=
\frac{L_u+L_v-L_{u+v}}{L_uL_vL_{u+v}}.
\end{equation}
This is positive by the strict triangle inequality
$L_{u+v}<L_u+L_v$ \cite[Section~2]{McShaneRivinTori}. We obtained the following expansion independently of
O'Sullivan's formula \cite[Proposition~6.5]{OSullivan2026},
which generalizes Zagier's formula for the Markoff counting
constant \cite[equation~(3)]{Zagier1982}.
\begin{proposition}[Farey area expansion]
\label{prop:farey-expansion}
The polygons $P_K(X)$ are nested, with areas
$$
\A_K(X)=\A_1(X)+
\sum_{\substack{(u,v)\in\mathscr F\\h(u+v)\leq K}}S_X(u,v)
\xrightarrow[K\to\infty]{}
\A(X)=\A_1(X)+\sum_{(u,v)\in\mathscr F}S_X(u,v).
$$
\end{proposition}

\begin{proof}
Increasing $K$ only adds boundary points of $\B_X$, so the polygons are
nested. Since primitive directions are dense and the norm is continuous,
$P_K(X)$ converges to $\B_X$ in the Hausdorff metric. Hence
$
\A_K(X)$ converges to $\A(X)
$
by \cite[Theorem~1.8.20]{Schneider}.
Summing $S_X(u,v)$ over all insertions of height at most $K$ gives
the finite formula, and letting $K\to\infty$ gives the expansion of $\A$.
\end{proof}

We record three facts that will be used repeatedly. First,
Proposition~\ref{prop:farey-expansion} gives the tail identity
\begin{equation}
\label{eq:farey-tail}
\A(X)-\A_K(X)
=
\sum_{\substack{(u,v)\in\mathscr F\\h(u+v)>K}}
S_X(u,v).
\end{equation}

Second, at sector height $H\geq2$, each initial sector contains exactly
$\varphi(H)$ inserted classes, where
$\varphi(H)=\#\{1\leq p<H:\gcd(p,H)=1\}$ is the Euler totient function.
Indeed, these classes correspond to primitive pairs $p,q>0$ with
$p+q=H$. Hence
\begin{equation}
\label{eq:farey-height-count}
\#\{(u,v)\in\mathscr F:h(u+v)=H\}
=3\varphi(H)\leq3(H-1).
\end{equation}

Third, we write $\A_K(x,y,z)$ for the polygon area
$\A_K(X)$. Permuting the vertices of the initial Farey
triangle simply permutes the sectors, preserving their
heights and lattice area. Thus
$$
\A_K(\sigma(x,y,z))=\A_K(x,y,z)
$$
for every permutation $\sigma$ of the three coordinates. Furthermore, since throughout the reduced region we have $z=z_-(x,y)$, we can also write
$$
\A_K(x,y)=\A_K(x,y,z_-(x,y)),
$$
and similarly for $\A$.
Near $(3,3)$, the functions $\A_K$ are real analytic
by the trace recurrence \eqref{eq:vieta}, and $\A$
is real analytic by
\cite[Section~3, Corollary~1]{McShaneRivinTori}.

\subsection{Derivatives and symmetry at the modular point}
\label{sec:differential-tools}
We explain how cyclic symmetry forces the first derivatives
to vanish at the modular point. We work on the Markoff surface
$$
\Sigma=\{(x,y,z)\in\R^3:x^2+y^2+z^2=xyz\},
$$
with modular point $p=(3,3,3)$
(see Figure~\ref{fig:markoff-surface-tangent-plane}).
The following lemma is an elementary consequence of cyclic symmetry (see \cite{Palais1979}).

\begin{lemma}[Order-three symmetry at the modular torus]
\label{lem:symmetry-at-modular}
Suppose $\widetilde F$ is continuously differentiable on
$\Sigma$ near $p=(3,3,3)$ and invariant under cyclic permutation of the
coordinates. On the branch $z=z_-(x,y)$, define
$$
F(x,y)=\widetilde F(x,y,z_-(x,y)).
$$
Then $\nabla F(3,3)=0$.
\end{lemma}
\begin{figure}[ht]
\centering

\begin{tikzpicture}
\begin{axis}[
    width=10.5cm,
    height=8.5cm,
    view={210}{24},
    axis lines=center,
    axis equal image,
    xlabel={$x$},
    ylabel={$y$},
    zlabel={$z$},
    xmin=2.1, xmax=6.9,
    ymin=2.1, ymax=6.9,
    zmin=2.1, zmax=6.9,
    ticks=none,
    enlargelimits=false,
    clip=false,
    unbounded coords=jump,
]

\def\Rho{0.50}
\def\PlaneRho{0.16}


\addplot3[
    mesh,
    color=black!70,
    line width=0.32pt,
    samples=27,
    samples y=27,
    domain=-\Rho:\Rho,
    y domain=-\Rho:\Rho,
]
(
{
ifthenelse(
max(abs(x),max(abs(y),abs(x+y))) <= \Rho,
exp(x)*(exp(2*x)+exp(2*y)+exp(-2*x-2*y)),
nan
)
},
{
ifthenelse(
max(abs(x),max(abs(y),abs(x+y))) <= \Rho,
exp(y)*(exp(2*x)+exp(2*y)+exp(-2*x-2*y)),
nan
)
},
{
ifthenelse(
max(abs(x),max(abs(y),abs(x+y))) <= \Rho,
exp(-x-y)*(exp(2*x)+exp(2*y)+exp(-2*x-2*y)),
nan
)
}
);

\addplot3[
    surf,
    shader=flat,
    draw=gray!55!black,
    fill=gray!55,
    opacity=0.42,
    samples=2,
    samples y=2,
    variable=u,
    variable y=v,
    domain=-\PlaneRho:\PlaneRho,
    y domain=-\PlaneRho:\PlaneRho,
]
(
    {3+3*u},
    {3+3*v},
    {3-3*u-3*v}
);

\addplot3[
    only marks,
    mark=*,
    mark size=1.2pt,
    black
]
coordinates {(3,3,3)};

\node[
    anchor=west,
    inner sep=2pt
]
at (axis cs:2.62,3.02,3.02)
{$p=(3,3,3)$};

\end{axis}
\end{tikzpicture}

\caption{
The Markoff surface near $p=(3,3,3)$ and its affine tangent
plane $
p+T_p\Sigma
$.
}
\label{fig:markoff-surface-tangent-plane}
\end{figure}
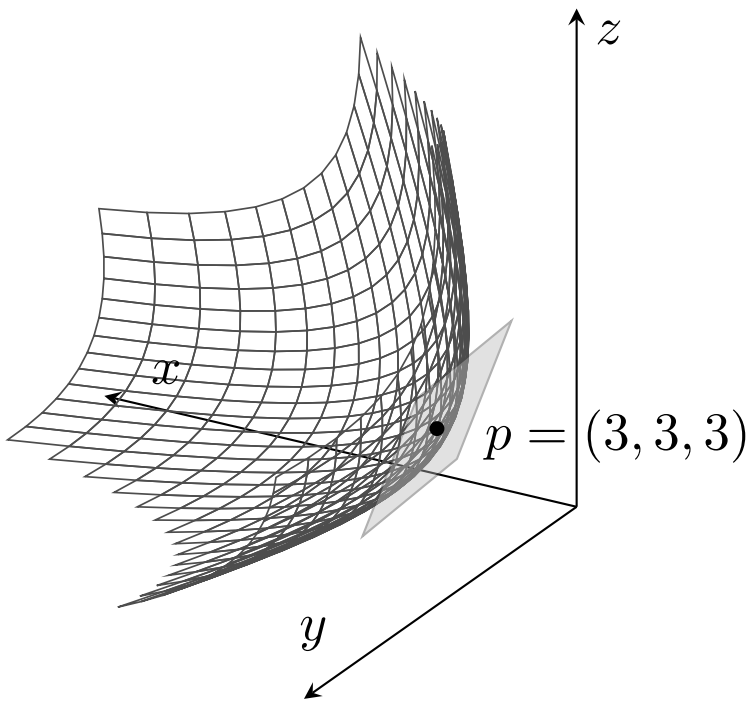
\begin{proof}
Since $\nabla(x^2+y^2+z^2-xyz)(p)=(-3,-3,-3)$,
the tangent plane is $T_p\Sigma=\{a+b+c=0\}$ (Figure~\ref{fig:markoff-surface-tangent-plane}). By \eqref{eq:cyclic-trace-permutation}, $\rho$ fixes $p=(3,3,3)$
and acts on $T_p\Sigma$ as a rotation through $120^\circ$.
Hence the three vectors $\xi,\rho\xi,\rho^2\xi$ sum to zero for every $\xi\in T_p\Sigma$.
Cyclic invariance makes the directional derivatives along these
vectors equal, so linearity gives
$$
3D_\xi\widetilde F(p)
=
D_{\xi+\rho\xi+\rho^2\xi}\widetilde F(p)
=
0.
$$
Thus all directional derivatives of $\widetilde F$ at $p$
vanish, and the chain rule gives $\nabla F(3,3)=0$.
\end{proof}

\section{Farey polygon estimates}
\label{sec:shared-estimates}

For the area comparisons in Sections~\ref{sec:large-systole}
and~\ref{sec:short-systole}, we need an upper bound for
$\A(\Xmod)$ and estimates for the variation of $\A_6$ and
$\A-\A_6$. We begin with some properties of the area added
by a single Farey insertion.

\subsection{Length and added-area estimates}
\label{sec:local}

Recall that the area added by inserting $u+v$ depends only
on the three lengths $L_u,L_v,L_{u+v}$ by \eqref{eq:area-gain}.
We wish to express it in terms of $L_u,L_v$ alone. By the Markoff equation, the traces $x_{u+v}$ and $x_{u-v}$
are the roots of
\begin{equation}
\label{eq:2trace}
T^2-x_ux_vT+x_u^2+x_v^2=0.
\end{equation}
If the initial Farey triangle is reduced, then for every
$(u,v)\in\mathscr F$, the proof of
Proposition~\ref{prop:markoff-reduction} gives
$x_{u+v}\geq x_{u-v}$.
Solving \eqref{eq:2trace} and substituting
$x_w=2\cosh(L_w/2)$ gives
\begin{equation}
\label{eq:child-length}
\cosh\frac{L_{u\pm v}}{2}
=
\cosh\frac{L_u}{2}\cosh\frac{L_v}{2}
\pm 
\sqrt{\sinh^2\frac{L_u}{2}\sinh^2\frac{L_v}{2}-1}.
\end{equation}

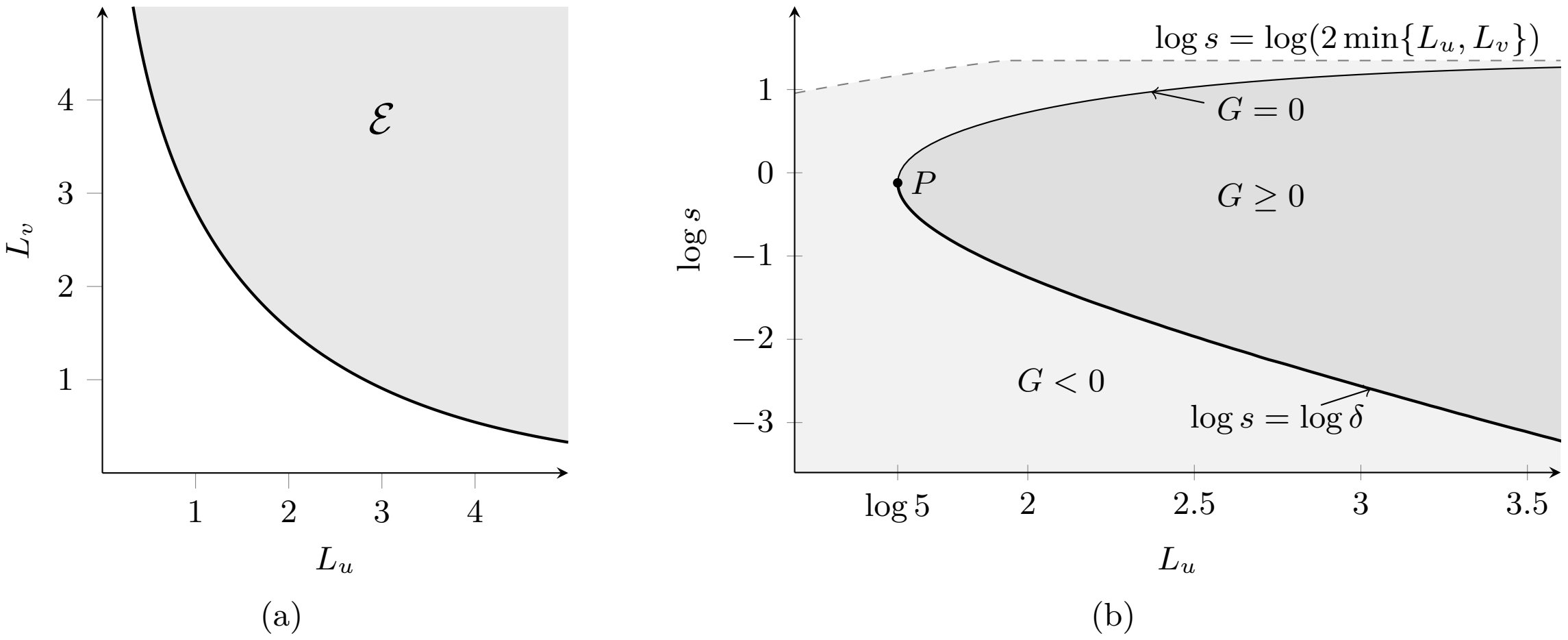
\begin{figure}[ht]
\centering
\pgfmathsetmacro{\Lv}{2*ln((3+sqrt(5))/2)}
\begin{minipage}[b]{0.39\textwidth}
\centering
\begin{tikzpicture}
\begin{axis}[
    width=4.5cm,
    height=4.5cm,
    scale only axis,
    axis equal image,
    axis lines=left,
    xlabel={$L_u$},
    ylabel={$L_v$},
    xmin=0, xmax=5,
    ymin=0, ymax=5,
    xtick={1,2,3,4},
    ytick={1,2,3,4},
    label style={font=\small},
    tick label style={font=\small},
    tick align=outside,
    enlargelimits=false,
    clip=true,
    samples=201,
]

\addplot[
    draw=none,
    fill=gray!18,
    domain=0.329080436069:5,
]
{2*ln((exp(x/2)+1)/(exp(x/2)-1))}
-- (axis cs:5,5)
-- (axis cs:0.329080436069,5)
-- cycle;

\addplot[black,thick,domain=0.329080436069:5]
{2*ln((exp(x/2)+1)/(exp(x/2)-1))};

\node[font=\large]
at (axis cs:3.0,3.8)
{$\mathcal E$};

\end{axis}
\end{tikzpicture}
\par\small (a)
\end{minipage}%
\hfill
\begin{minipage}[b]{0.58\textwidth}
\centering
\begin{tikzpicture}[font=\small,declare function={
  l(\s)=2*ln((3*cosh(\s)+sqrt(9*cosh(\s)^2-5))/sqrt(5));
}]
\begin{axis}[
  width=7.4cm,height=4.5cm,scale only axis,
  axis lines=left,axis on top,
  label style={font=\small},tick label style={font=\small},
  xlabel={$L_u$},ylabel={$\log s$},
  xmin=1.3,xmax=3.6,ymin=-3.6,ymax=2,
  xtick={1.609437912,2,2.5,3,3.5},
  xticklabels={$\log5$,$2$,$2.5$,$3$,$3.5$},
  ytick={-3,-2,-1,0,1},samples=81]

\addplot[draw=none,fill=gray!10,domain=1.3:3.6]
  {ln(2*min(x,\Lv))}
  -- (axis cs:3.6,-3.6)
  -- (axis cs:1.3,-3.6) \closedcycle;

\addplot[gray,dashed,domain=1.3:3.6]
  {ln(2*min(x,\Lv))};

\addplot[black,fill=gray!25,domain=-1.5:1.5]
  ({l(x)},{ln(l(x)+\Lv-l(x+\Lv/2))}) \closedcycle;

\addplot[black, thick,domain=0:1.5,samples=101]
  ({l(x)},{ln(l(x)+\Lv-l(x+\Lv/2))});

\node at (axis cs:2.7,-.3) {$G\geq0$};

\node at (axis cs:2.7,.77) {$G=0$};
\draw[->,thin]
  (axis cs:2.53,.84) -- (axis cs:2.37,0.972228);

\node at (axis cs:2.75,-2.96) {$\log s=\log\delta$};
\draw[->,thin]
  (axis cs:2.88,-2.79) -- (axis cs:3.03,-2.596560);

\node at (axis cs:2.1,-2.5) {$G<0$};

\fill (axis cs:1.609437912,-.12099331) circle (1.3pt)
  node[right] {$P$};

\node[anchor=north east] at (axis cs:3.58,1.95)
  {$\log s=\log(2\min\{L_u,L_v\})$};

\end{axis}
\end{tikzpicture}
\par\small (b)
\end{minipage}
\caption{(a) The convex domain $\mathcal E$.
(b) A vertical slice of the convex region $\{G\geq0\}$
at $L_v=2\arccosh(3/2)$.
Its bold lower boundary is the graph of $\log\delta$,
and its two boundary branches meet at $P$.}
\label{fig:deficit-domains}
\end{figure}

The right-hand side is defined on the domain
\begin{equation}
\label{eq:sector-length-domain}
\mathcal E=\{(L_u,L_v)\in(0,\infty)^2:
\sinh(L_u/2)\sinh(L_v/2)\geq1\},
\end{equation}
shown in Figure~\ref{fig:deficit-domains}(a).
We can therefore regard $L_{u+v}$ as a function of two
independent variables $L_u,L_v$ on $\mathcal E$.
On $\mathcal E$, we define the \emph{length deficit} $\delta$
and the \emph{added-area function} $\mathcal D$ by
\begin{equation}
\label{eq:length-deficit}
\begin{aligned}
\delta(L_u,L_v)&=L_u+L_v-L_{u+v},\\
\mathcal D(L_u,L_v)&=\frac{\delta(L_u,L_v)}{L_uL_vL_{u+v}}.
\end{aligned}
\end{equation}

\begin{proposition}[Properties of the deficit and added area]
\label{prop:defect-convexity}
The domain $\mathcal E$ is convex.
Both $\delta$ and $\mathcal D$ are positive, symmetric,
and strictly decreasing in each variable on $\mathcal E$.
Their logarithms are convex, and hence so are the functions
themselves.
\end{proposition}

\begin{proof}
Since $\log\sinh t$ is concave for $t>0$, so is the function
$\log\sinh(L_u/2)+\log\sinh(L_v/2)$.
The domain $\mathcal E$ is precisely the region where this
function is nonnegative, and is therefore convex.
Substituting the larger trace root
$T=2\cosh((L_u+L_v-\delta)/2)$ into \eqref{eq:2trace}
and factoring gives
\begin{equation}
\label{eq:deficit-product}
4e^{-L_u-L_v+\delta/2}
=
(1-e^{-\delta/2})
(1-e^{-L_u+\delta/2})
(1-e^{-L_v+\delta/2})
(1-e^{-L_u-L_v+\delta/2}).
\end{equation}
To realize the graph of $\log\delta$ as the lower boundary
of a convex set (Figure~\ref{fig:deficit-domains}(b)), replace $\delta$ in \eqref{eq:deficit-product}
by a variable $s$ and define $G$ as the logarithm of the ratio
of the right-hand side to the left-hand side on the domain
$$
\{(L_u,L_v,s)\in(0,\infty)^3:s<2\min\{L_u,L_v\}\},
$$
where all four factors are positive.
For fixed $(L_u,L_v)\in\mathcal E$, bounding the square root in \eqref{eq:2trace} by
$\sinh(L_u/2)\sinh(L_v/2)$ and using the addition formulas
for $\cosh$, we obtain
$|L_u-L_v|<L_{u\pm v}<L_u+L_v$.
As $s$ runs from $0$ to $2\min\{L_u,L_v\}$, the trace
$2\cosh((L_u+L_v-s)/2)$ decreases strictly.
The larger trace root therefore gives the smaller zero
$\delta(L_u,L_v)$ of $G$.
The two zeros coincide on $\partial\mathcal E$.

By convexity of the exponential function, the inequalities
$s<2L_u$ and $s<2L_v$ define a convex domain in the variables
$(L_u,L_v,\log s)$. We claim that $G$ is concave in these
variables. To see this, note that $\log(1-e^{-r})$ is increasing
and concave for $r>0$. It is also concave as a function of
$\log r$, since its derivative with respect to $\log r$
is $r/(e^r-1)$, which decreases with $r$.
The latter property handles $r=s/2$ while the former handles the
positive concave arguments
$L_u-s/2$, $L_v-s/2$, and $L_u+L_v-s/2$.
Subtracting the convex logarithm of the left-hand side,
$\log4-L_u-L_v+s/2$, preserves concavity.

The set $\{G\geq0\}$ is therefore convex in $(L_u,L_v,\log s)$.
At fixed parent lengths, $G$ tends to $-\infty$ at each end of
$0<s<2\min\{L_u,L_v\}$. Each vertical section of $\{G\geq0\}$
is thus the interval between the two zeros. Its lower endpoint is
$\log\delta(L_u,L_v)$, which is consequently convex as a function
of the parent lengths (Figure~\ref{fig:deficit-domains}(b)).
At fixed $s$, increasing either parent length strictly increases $G$.
The old smaller zero then lies strictly between the new zeros,
so $\delta$ strictly decreases in each parent length.
Since $\delta$ is convex, $L_{u+v}=L_u+L_v-\delta$ is concave.
It is also strictly increasing in each parent length. Consequently,
$$
\log\mathcal D
=\log\delta-\log L_u-\log L_v-\log L_{u+v}
$$
is convex, so $\mathcal D$ is convex.
Moreover, $\mathcal D$ strictly decreases because its numerator
strictly decreases and its denominator strictly increases.
Both functions are positive and symmetric.
\end{proof}

We next bound the deficit and its first derivatives.
For a function $f$ of the two parent lengths, write
$f_i=\partial_i f$, with $\partial_1=\partial/\partial L_u$
and $\partial_2=\partial/\partial L_v$.

\begin{proposition}[Bounds for the length deficit]
\label{prop:scalar-defect}
If $L_u,L_v\geq L_0=236/125$ and $\max\{L_u,L_v\}\geq84/25$,
then
$$
0<\delta<11e^{-L_u-L_v}<\frac3{50},\qquad
0<-\delta_1,-\delta_2<20e^{-L_u-L_v}.
$$
\end{proposition}

\begin{proof}
The length hypotheses place $(L_u,L_v)$ in the interior of
$\mathcal E$, since $\sinh(L_0/2)>1$. We use the function $G$ from the
proof of Proposition~\ref{prop:defect-convexity}. Its smaller zero in
$s$ is $\delta(L_u,L_v)$.
The bounds in \eqref{eq:exp-remainder} with $N=6$ give
\begin{equation}
\label{eq:basic-exponential-bounds}
e^{-L_0}<\frac{19}{125},\qquad
e^{-42/25}<\frac3{16}.
\end{equation}
By symmetry, assume $L_v\geq84/25$. Then
$e^{-L_u-L_v}<171/32000$ by \eqref{eq:basic-exponential-bounds}.
For $0<s\leq3/50$, the geometric series gives
$e^{s/2}\leq e^{3/100}<100/97<31/30$, and hence
$$
\begin{aligned}
e^{-L_u+s/2}&<\frac16,&
e^{-L_v+s/2}&<\frac1{25},&
e^{-L_u-L_v+s/2}&<\frac1{150}.
\end{aligned}
$$
At $s=11e^{-L_u-L_v}<3/50$, these estimates and
$1-e^{-s/2}>(s/2)e^{-s/2}$ give
$$
\begin{aligned}
e^{G(L_u,L_v,11e^{-L_u-L_v})}
&>\frac{11}{8}\left(\frac{30}{31}\right)^2
\frac56\frac{24}{25}\frac{149}{150}
>1.
\end{aligned}
$$
Since $G\to-\infty$ as $s\to0$, its smaller zero satisfies
$\delta<11e^{-L_u-L_v}<3/50$. Differentiate $G$ with $s$ independent, then set $s=\delta$.
The preceding bounds give $0<G_i<5/4$ and
$$
G_s>\frac{30}{31\delta}
-\frac12\left(1+\frac15+\frac1{24}+\frac1{149}\right)
>\frac9{10\delta}.
$$
Differentiating $G(L_u,L_v,\delta(L_u,L_v))=0$ yields
$-\delta_i=G_i/G_s<(25/18)\delta<20e^{-L_u-L_v}$.
\end{proof}

\subsection{The area formula for $P_6$}
\label{sec:finite}

We express $\A_6$ explicitly in terms of the initial traces
$(x,y,z)$ using the Farey subdivision.

A trace $T>2$ determines the geodesic length
$$
L(T)=2\log\frac{T+\sqrt{T^2-4}}2.
$$
 Write $f(T)=1/L(T)$. By the determinant calculation preceding \eqref{eq:area-gain},
two consecutive vertices with traces $T,T'$ form a triangle
with the origin of area $\frac12 f(T)f(T')$. This triangle and
its antipodal copy together contribute $f(T)f(T')$ to $\A_6(X)$.

\begin{figure}[ht]
\centering
\begin{tikzpicture}[x=6cm,y=6cm,font=\small,
  line cap=round,line join=round]
\coordinate (O) at (0,0);

\def\SixVertices{%
  \coordinate (V0) at (0.5195217303,0);
  \coordinate (V1) at (0.5369382527,0.0894897088);
  \coordinate (V2) at (0.5405549535,0.1081109907);
  \coordinate (V3) at (0.5460149253,0.1365037313);
  \coordinate (V4) at (0.5548207610,0.1849402537);
  \coordinate (V5) at (0.5598131241,0.2239252497);
  \coordinate (V6) at (0.5672963286,0.2836481643);
}

\foreach \a/\b/\c/\d/\shade in {
  1/0/0/1/10,
  1/1/0/-1/30,
  1/1/-1/0/10,
  0/1/1/0/30,
  0/1/-1/-1/10,
  -1/0/1/1/30}{
  \begin{scope}[cm={\a,\b,\c,\d,(0,0)}]
    \SixVertices
    \path[fill=black!\shade]
      (O)--(V0)--(V1)--(V2)--(V3)
      --(V4)--(V5)--(V6)--cycle;
  \end{scope}
}

\foreach \a/\b/\c/\d in {
  1/0/0/1,
  1/1/0/-1,
  1/1/-1/0,
  0/1/1/0,
  0/1/-1/-1,
  -1/0/1/1}{
  \begin{scope}[cm={\a,\b,\c,\d,(0,0)}]
    \SixVertices
    \foreach \i in {1,...,5}
      \draw[black!45,thin] (O)--(V\i);
    \draw[black!80,semithick] (V0)--(O)--(V6);
    \draw[thick]
      (V0)--(V1)--(V2)--(V3)--(V4)--(V5)--(V6);
  \end{scope}
}

\foreach \n/\px/\py in {
  1/0.3824960076/0.1026618098,
  2/0.3824960076/0.2798341977,
  3/0.2798341977/0.3824960076,
  4/0.1026618098/0.3824960076,
  5/-0.1026618098/0.2798341977,
  6/-0.2798341977/0.1026618098}{
  \node[fill=white,circle,inner sep=1.5pt]
    at (\px,\py) {\n};
}

\SixVertices
\fill (O) circle[radius=0.8pt];
\node[below] at (O) {$0$};
\node[below] at (V0) {$x=3$};
\node[above right]
  at (0.5195217303,0.5195217303) {$z=3$};
\node[above] at (0,0.5195217303) {$y=3$};

\foreach \i/\ty/\name in {
  1/0.055/{T_5=267},
  2/0.120/{T_4=102},
  3/0.185/{T_3=39},
  4/0.250/{T_2=15},
  5/0.315/{T_*=87},
  6/0.380/{T_1=6}}{
  \fill (V\i) circle[radius=0.8pt];
  \draw[black!70,thin] (V\i)--(0.70,\ty)
    node[right,inner sep=1pt] {$\name$};
}
\end{tikzpicture}

\caption{The upper half of $P_6(\Xmod)$ in the basis
$(\alpha,\beta)$ of Figure~\ref{fig:area-comparison}(b).
The six alternately shaded groups correspond respectively to
the permutations $(x,y,z)$, $(z,y,x)$, $(z,x,y)$,
$(y,x,z)$, $(y,z,x)$, and $(x,z,y)$.
Each group contains six triangles.
The trace labels are shown for the first group.}
\label{fig:p6-six-permutations}
\end{figure}
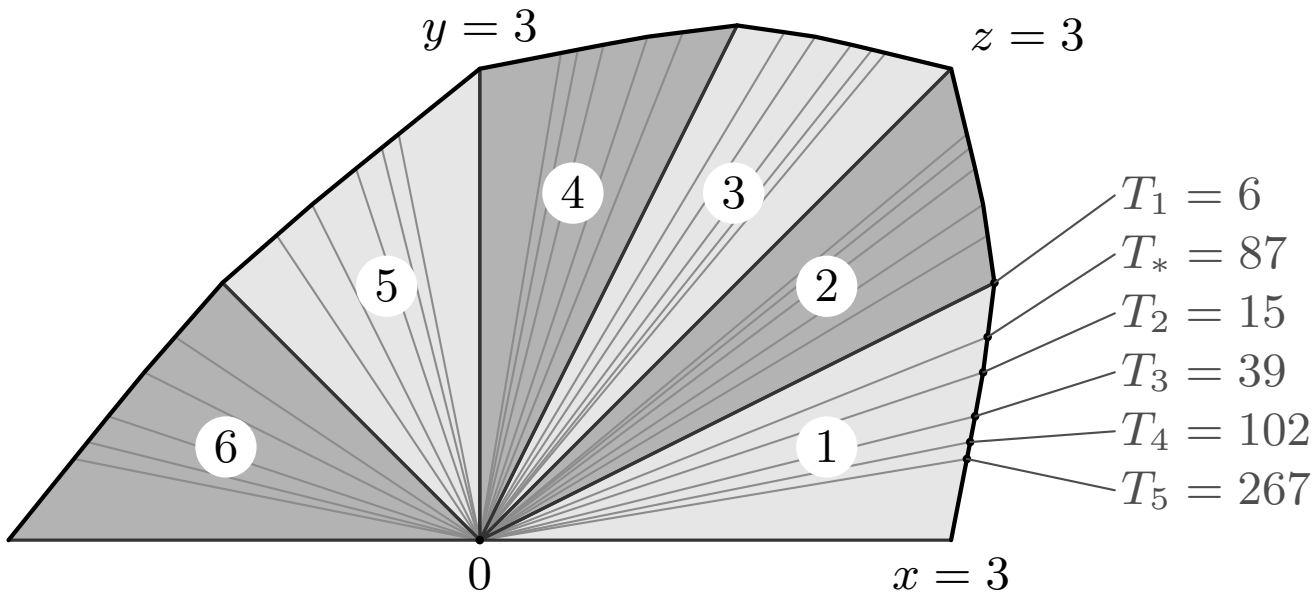

Recall the ordered homology basis $(\alpha,\beta)$ from
Subsection~\ref{sec:farey-area}, chosen so that
$(x_\alpha,x_\beta,x_{\alpha+\beta})=(x,y,z)$.
Applying all integer powers of the Dehn twist about $\alpha$ to
$\beta$ gives the classes $(n+1)\alpha+\beta$ for $n\in\Z$.
These classes form the \emph{fan based at $\alpha$}, and their
traces are $T_n=x_{(n+1)\alpha+\beta}$.
The Vieta relation \eqref{eq:vieta} gives the fan recurrence
\begin{equation}
\label{eq:sector-trace-recursion}
T_{-1}=y,\qquad
T_0=z,\qquad
T_{n+1}=xT_n-T_{n-1}
\qquad\text{ for }n\in\Z.
\end{equation}
For $P_6$, take $T_1,\ldots,T_5$, of sector heights $2,\ldots,6$,
and insert $5\alpha+2\beta$ between $2\alpha+\beta$ and
$3\alpha+\beta$. Its trace is $T_*=T_1T_2-x$, and its sector
height is five since
$$
5\alpha+2\beta=3\alpha+2(\alpha+\beta).
$$
The boundary order is
$$
x,T_5,T_4,T_3,T_2,T_*,T_1.
$$
The six permutations of $(x,y,z)$ give the two sides of the fans
about the three initial curves, together with these six additional
insertions (Figure~\ref{fig:p6-six-permutations}). Thus
\begin{equation}
\label{eq:height-six-polygon-area}
\A_6(X)
=\sum_{\sigma\in\mathfrak S_3}
\left(
f(x)f(T_5)+f(T_*)\bigl(f(T_1)+f(T_2)\bigr)
+\sum_{n=2}^{4}f(T_n)f(T_{n+1})
\right)\circ\sigma.
\end{equation}
At the modular point,
$$
(x,T_1,T_2,T_3,T_4,T_5,T_*)=(3,6,15,39,102,267,87).
$$

\subsection{An upper bound for the modular area}
\label{sec:modular-area}

We estimate the omitted area $(\A-\A_6)(\Xmod)$ and combine
it with the explicit formula for $\A_6(\Xmod)$ to obtain
the upper bound for $\A(\Xmod)$ needed in
Section~\ref{sec:short-systole}.

\begin{lemma}
\label{lem:small-modular-remainder}
One has $0<\A(\Xmod)-\A_6(\Xmod)<0.000005$.
\end{lemma}
\begin{proof}
We bound the contributions from height seven onward by a
geometric series.

Let $u_0,v_0$ be the endpoints of an initial sector and write
$w=pu_0+qv_0$, so $h(w)=p+q$. The symmetry exchanging $u_0,v_0$
gives $\|pu_0+qv_0\|_{\Xmod}=\|qu_0+pv_0\|_{\Xmod}=L_w$.
The triangle inequality therefore yields
$$
(p+q)\|u_0+v_0\|_{\Xmod}
\leq \|pu_0+qv_0\|_{\Xmod}+\|qu_0+pv_0\|_{\Xmod}
=2L_w.
$$
Since $u_0+v_0$ has trace $6$, its length is
$\|u_0+v_0\|_{\Xmod}=2\operatorname{arccosh}3$. Hence
\begin{equation}
\label{eq:modular-height-bound}
L_w\geq h(w)\operatorname{arccosh}3>\frac74h(w),
\qquad
e^{-\operatorname{arccosh}3}=3-2\sqrt2<\frac{43}{250}.
\end{equation}
For every parent pair $(u,v)$ with total height $H=h(u)+h(v)\geq7$,
the parents satisfy the hypotheses of Proposition~\ref{prop:scalar-defect}.
Indeed, every length is at least $2\arccosh(3/2)>236/125$, and
one parent has height at least four. Thus \eqref{eq:modular-height-bound}
gives
$$
S_{\Xmod}(u,v)<\frac{11(43/250)^H}{(7/4)^3h(u)h(v)H}.
$$
Since $h(u)h(v)\geq H-1$, the height count
\eqref{eq:farey-height-count} gives
\begin{equation*}
\A(\Xmod)-\A_6(\Xmod)
<\frac{33(43/250)^7}{7(7/4)^3(1-43/250)}
<0.000005.
\qedhere
\end{equation*}
\end{proof}

\begin{proposition}[An elementary modular upper bound]
\label{prop:modular-upper-new}
One has $\A(\Xmod)<0.892$.
\end{proposition}
\begin{proof}
Evaluating \eqref{eq:height-six-polygon-area} at the modular torus
and bounding the logarithms by \eqref{eq:log-remainder} gives
$$
\A_6(\Xmod)<0.89183.
$$
Lemma~\ref{lem:small-modular-remainder} therefore gives $
\A(\Xmod)<0.89183+0.000005
<0.892.$
\end{proof}

\subsection{Taylor expansion of the polygon area}
\label{sec:taylor-expansion}

To exploit permutation symmetry in the Taylor expansion of
$\A_6$ at the modular point, we introduce the logarithmic coordinates
$$
(u,v,w):=(\log x,\log y,\log z)
-\frac{\log(xyz)}3(1,1,1).
$$
Then $u+v+w=0$, and the modular triple $(3,3,3)$ corresponds
to the origin. These coordinates are linearly related to the
shear coordinates discussed in \cite{Bonahon2018}.
Permuting the traces simply permutes $u,v,w$, so every
homogeneous Taylor term of $\A_6$ is symmetric. The Markoff equation gives
\begin{equation}
\label{eq:shape-trace-parametrization}
(x,y,z)=(e^{2u}+e^{2v}+e^{2w})(e^u,e^v,e^w).
\end{equation}
Conversely, this parametrization satisfies the Markoff equation
whenever $u+v+w=0$. We call $(u,v,w)$ reduced logarithmic coordinates if the
corresponding trace triple is reduced. By
\eqref{eq:shape-trace-parametrization}, this is equivalent to
\begin{equation}
    \label{eq:reducedLog}
    u\leq v\leq w,
\qquad
e^{2(u-w)}+e^{2(v-w)} \ge 1.
\end{equation}
The quantity $p_2$ introduced in \eqref{eq:p_2} becomes
$$
p_2=\frac13\bigl((u-v)^2+(v-w)^2+(w-u)^2\bigr)
=u^2+v^2+w^2.
$$
In these coordinates, we expand $\A_6$ at $u=v=w=0$.
Symmetry in $u,v,w$ makes each homogeneous Taylor term a symmetric
polynomial, hence by the fundamental theorem of symmetric polynomials
\cite[p.~21, Remark following (2.4)]{Macdonald},
each homogeneous Taylor term is a polynomial in
$u+v+w$, $uv+vw+wu$, and $uvw$.
Put $p_3=u^3+v^3+w^3$. Since $u+v+w=0$,
$uv+vw+wu=-p_2/2$ and $uvw=p_3/3$, only $p_2,p_3$ are needed.
Moreover, the symmetric linear term vanishes since $u+v+w=0$.
Thus, near the modular point, we have
\begin{equation}
\label{eq:homogeneous-area-expansion}
\A_6(u,v,w)=\A_6(\Xmod)+\sum_{n=2}^{\infty}H_n(u,v,w),
\end{equation}
where $H_n$ is the homogeneous Taylor term of degree $n$.
The Taylor expansion through degree eight has the form
\begin{equation}
\label{eq:degree-eight-expansion}
\begin{aligned}
\A_6(X)-\A_6(\Xmod)
={}&c_{2,0}p_2+c_{3,0}p_3+c_{4,0}p_2^2+c_{5,0}p_2p_3
+c_{6,0}p_2^3+c_{6,1}p_3^2\\
&+c_{7,0}p_2^2p_3+c_{8,0}p_2^4+c_{8,1}p_2p_3^2+R_9,
\end{aligned}
\end{equation}
where $R_9$ contains the terms of degree at least nine. 
\begin{lemma}[Four directions determine the coefficients]
\label{lem:four-directions}
For $2\leq n\leq19$, let $\epsilon$ be zero for even $n$ and one for
odd $n$, and put $m=(n-3\epsilon)/2$. There are unique real constants
$c_{n,k}$ such that
\begin{equation}
\label{eq:invariant-homogeneous-form}
H_n=p_3^\epsilon\sum_{k=0}^{\lfloor m/3\rfloor}
c_{n,k}p_2^{m-3k}p_3^{2k}.
\end{equation}
These constants are determined by the values
$H_n(1,-s,s-1)$ for $s\in\{1/10,2/10,3/10,4/10\}$.
These are the coefficients of $t^n$ in the Taylor expansions
at $t=0$ of $\A_6(t,-st,(s-1)t)$.
\end{lemma}

\begin{proof}
As in \eqref{eq:degree-eight-expansion}, permutation symmetry
expresses each $H_n$ as a polynomial in $p_2,p_3$.
Homogeneity gives \eqref{eq:invariant-homogeneous-form}.
Along the ray $(u,v,w)=t(1,-s,s-1)$, we have
$
p_2=t^2p_2(s),$ and $
p_3=t^3p_3(s),
$
where
$$
p_2(s):=2(1-s+s^2),
\qquad
p_3(s):=3s(1-s).
$$
Since $H_n$ is homogeneous of degree $n$, $H_n(1,-s,s-1)$ is the coefficient of $t^n$ in
$\A_6(t,-st,(s-1)t)$.
Factoring out $p_2(s)^m p_3(s)^\epsilon$, we put
$
q(s)=p_3(s)^2/p_2(s)^3
$
and obtain
\begin{equation}
\label{eq:one-variable-coefficient-polynomial}
\frac{H_n(1,-s,s-1)}{p_2(s)^m p_3(s)^\epsilon}
=\sum_{k=0}^{d}c_{n,k}q(s)^k,
\qquad d=\lfloor m/3\rfloor.
\end{equation}
Since $n\leq19$, one has $d\leq3$. Note that $q(s)>0$ on $(0,1/2)$ and its logarithmic derivative is
$$
\frac{q'(s)}{q(s)}
=(1-2s)\left(\frac2{s(1-s)}+
\frac3{1-s+s^2}\right)>0.
$$
Thus if we put $s_j=(j+1)/10$ for
$0\leq j\leq d$, then the values $q(s_j)$ are distinct, and
$p_3(s_j)>0$. Evaluating
\eqref{eq:one-variable-coefficient-polynomial} at these $d+1$ points
gives a linear system in $c_{n,0},\ldots,c_{n,d}$.
Its coefficient matrix $V$ has Vandermonde determinant
$
\det V=\prod_{0\leq i<j\leq d}
\bigl(q(s_j)-q(s_i)\bigr)\ne0.
$
Thus the system determines every coefficient in
\eqref{eq:invariant-homogeneous-form}.
\end{proof}

For each substitution, we expand the traces using
\eqref{eq:sector-trace-recursion}, then expand their reciprocal
lengths and sum the products in \eqref{eq:height-six-polygon-area}.
Lemma~\ref{lem:taylor-coefficients} in
Appendix~\ref{app:taylor-coefficients} gives all coefficient bounds
through degree nineteen.

\subsection{Complex extension and Taylor remainder bounds}
\label{sec:larger-neighborhood}

To control the Taylor terms of $\A_6$ beyond degree nineteen, we extend
\eqref{eq:height-six-polygon-area} to complex values of $t$
along each line through the modular point in logarithmic coordinates.
We then bound the average
of $|\A_6|^2$ on the circle $|t|=3/8$ and use Parseval's
identity to estimate the Taylor remainder. The resulting bound will be used in
Proposition~\ref{thm:global-taylor-remainder}.

\begin{lemma}[Two elementary analytic estimates]
\label{lem:elementary-complex}
One has
\begin{equation}
\label{eq:complex-log-cosh-bound}
\operatorname{Re}\log\cosh z\geq
\frac{\operatorname{Re}(z^2)}2-\frac{|z|^4}{10}
 \text{ for } |z|\leq3/4,
\end{equation}
where the logarithm is zero at the origin. Also
\begin{equation}
\label{eq:linear-exponential-bound}
\operatorname{Re}e^z >\frac56-\frac{|z|}{2}
\text{ for }|z|\leq9/8.
\end{equation}
\end{lemma}
\begin{proof}
Write $z=x+iy$. For the first estimate, the identity
$
\cosh z=\cosh x\cos y+i\sinh x\sin y
$
gives
$$
|\cosh z|^2
=\cosh^2x\cos^2y+\sinh^2x\sin^2y
\geq\cosh^2x\cos^2y.
$$
Since $|y|\le |z| \le 3/4<\pi/2$, we have $\cos y>0$.
Taking square roots and logarithms therefore yields
\begin{equation}\label{eq:RelogCosh}
\operatorname{Re}\log\cosh z=\log|\cosh z|
\geq\log\cosh x+\log\cos y.  
\end{equation}
It thus suffices to bound these two real functions. For $s\geq0$, $0\leq\tanh s\leq s$ gives
$(\tanh s)'=1-\tanh^2s\geq1-s^2$.
Integrating twice from zero and using evenness gives, for every
$t\in\mathbb R$,
\begin{equation}\label{eq:logCosh}
\log\cosh t\geq\frac{t^2}{2}-\frac{t^4}{12} \geq\frac{t^2}{2}-\frac{t^4}{10}.
\end{equation}
Direct differentiation shows that
$(-\log\cos t-t^2/2)/t^4$ is increasing on $(0,\pi/2)$.
At $t=3/4$, this quotient is less than $1/10$.
Monotonicity and evenness therefore give
\begin{equation}\label{eq:logCos}\log\cos t\geq-t^2/2-t^4/10, \text{ for }|t|\leq3/4.
\end{equation}
Combining \eqref{eq:RelogCosh}, \eqref{eq:logCosh}, and
\eqref{eq:logCos} gives, for $|z|\leq3/4$,
$$
\operatorname{Re}\log\cosh z
\geq\frac{x^2-y^2}{2}-\frac{x^4+y^4}{10}
\geq\frac{\operatorname{Re}(z^2)}2-\frac{|z|^4}{10},
$$
which proves \eqref{eq:complex-log-cosh-bound}.

For the second estimate, apply $e^u\geq1+u$ with $u=x+\log 2$ gives
$$
e^x\geq\frac{1+x+\log2}{2}> \frac{x+5/3}{2}.
$$
Also,
$$
(|z|-x)(x+5/3)
\leq\frac{((|z|-x)+(x+5/3))^2}{4}<2.
$$
Multiplying by $|z|+x\geq0$ and using
$y^2=(|z|-x)(|z|+x)$ gives
$y^2(x+5/3)\le 2(|z|+x)$.
Thus, since $\cos y\geq1-y^2/2>0$,
\begin{equation*}
\operatorname{Re}e^z
=e^x\cos y>\frac{x+5/3}{2}-\frac{y^2(x+5/3)}4 \ge \frac{x+5/3}{2}-\frac{|z|+x}{2}
=\frac56-\frac{|z|}{2}.
\qedhere
\end{equation*}
\end{proof}

\begin{proposition}[Complex extension of the polygon area]
\label{prop:complex-three-eighths}
Fix $a,b,c\in\mathbb R$ satisfying
$a+b+c=0$ and $\max\{|a|,|b|,|c|\}=1$.
For $(u,v,w)=t(a,b,c)$, define $(x,y,z)$ by
\eqref{eq:shape-trace-parametrization}. Then
$F(t)=\A_6(x(t),y(t),z(t))$, initially defined for real $t$ near zero,
extends analytically to an open disk containing $|t|\leq3/8$.
On $|t|\leq3/8$, the lengths in the polygon formula satisfy
$\operatorname{Re}L_w>l_{h(w)}$, with the bounds in
\eqref{eq:complex-length-lower-bounds}.
\end{proposition}

\begin{proof}
The area formula \eqref{eq:height-six-polygon-area} is a finite sum
of terms $1/(L_uL_v)$, so we need lower bounds for $|L_u|$ and $|L_v|$.
Throughout, assume $|t|\leq3/8$ and put
$$
p=|\operatorname{Re}t|,
\qquad
q=|\operatorname{Im}t|,
\qquad
p^2+q^2\leq9/64.
$$

\emph{Step 1:} We first show $\operatorname{Re}x,\operatorname{Re}y,
\operatorname{Re}z>17/8$.
By \eqref{eq:shape-trace-parametrization} and $a+b+c=0$,
\begin{equation}
\label{eq:initial-trace-cosh-form}
x=e^{3at}+e^{(b-c)t}+e^{-(b-c)t}
=e^{3at}+2\cosh((b-c)t).
\end{equation}
Since $|b-c|+|a|=2\max\{|b|,|c|\}\leq2$,
we have $|(b-c)t|\leq3(2-|a|)/8\leq3/4$.
Using $\cosh s\geq1$ and $\cos s\geq1-s^2/2$ for real $s$ gives
\begin{equation}
\label{eq:initial-trace-cosh-bound}
\begin{aligned}
\operatorname{Re}\cosh((b-c)t)
&=\cosh((b-c)\operatorname{Re}t)
\cos((b-c)\operatorname{Im}t)\geq1-\frac9{128}(2-|a|)^2.
\end{aligned}
\end{equation}
Since $|3at|\leq9/8$, combining \eqref{eq:initial-trace-cosh-form},
\eqref{eq:initial-trace-cosh-bound}, and
\eqref{eq:linear-exponential-bound} gives
$$
\begin{aligned}
\operatorname{Re}x
&\geq\frac56-\frac{9|a|}{16}
+2-\frac9{64}(2-|a|)^2
=\frac{109}{48}-\frac9{64}|a|^2>\frac{17}{8}.
\end{aligned}
$$
The same argument applies to $y$ and $z$.

\emph{Step 2:} We show that $|xy-z|>\max\{|x|,|y|\}$.
The same argument applies after permuting $x,y,z$. We use
\begin{equation}
\label{eq:first-child-quotient}
\frac{xy-z}{x}=2e^{(b-c)t}\cosh((b-a)t).
\end{equation}
It suffices to show that $\log|(xy-z)/x|>0$.
Put $d=|b-a|\leq2$.
Since $2(b-c)=(b-a)-3c$ and $|c|\leq1$,
we have $|b-c|\leq(3+d)/2$.
Combining this with $|b-c|\leq2$, using $0\leq7p/4\leq1$, gives
\begin{equation}
\label{eq:Ine}
\begin{aligned}
|b-c|
&\leq\left(1-\frac{7p}{4}\right)2
+\frac{7p}{4}\frac{3+d}{2}=2+\frac{7p}{8}(d-1)
\leq2+\frac{7p}{16}(d^2-1).
\end{aligned}
\end{equation}
Taking logarithms of the modulus in \eqref{eq:first-child-quotient}
and applying \eqref{eq:complex-log-cosh-bound} gives
$$
\log\left|\frac{xy-z}{x}\right|
\geq\log2-|b-c|p+d^2(p^2-2/25),
$$
where we used $q^2\leq9/64-p^2$, and $d^4\leq4d^2$.
Now \eqref{eq:Ine}, $d^2\leq4$, and $9p^2/16<2/25$ yield
\begin{equation*}
\begin{aligned}
\log\left|\frac{xy-z}{x}\right|
&\geq\log2-2p+\frac{7p^2}{16}
+d^2\left(\frac{9p^2}{16}-\frac2{25}\right)\geq\log2-\frac8{25}-2p+\frac{43p^2}{16}>0.
\end{aligned}
\end{equation*}
Hence $|xy-z|>|x|$. Interchanging $x$ and $y$ gives
$|xy-z|>|y|$.

\emph{Step 3:} For the later use, we will show that $|xy-z|>14/5$.
Since $|a|,|b|,|c|\leq1$,
$$
\begin{aligned}
\left|e^{2at}+e^{2bt}+e^{2ct}\right|
&\geq\cos(2q)
\left(e^{2a\operatorname{Re}t}
+e^{2b\operatorname{Re}t}
+e^{2c\operatorname{Re}t}\right)\geq3\cos(2q).
\end{aligned}
$$
Combining this with \eqref{eq:shape-trace-parametrization},
\eqref{eq:first-child-quotient}, $|a-b|\leq2-|c|$, $\operatorname{Re}t \le p$, and $\operatorname{Im}t \le q$ gives
\begin{equation*}
\begin{aligned}
|xy-z|
\geq6\cos(2q)e^{-2c\operatorname{Re}t}
|\cosh((a-b)t)|\geq6\cos(2q)e^{-2|c|p}\cos((2-|c|)q).
\end{aligned}
\end{equation*}
By \eqref{eq:logCos}, $\log\cos s\geq-3s^2/5$ for $|s|\leq3/4$.
Since $(2-|c|)^2\leq4-3|c|$, it follows that
$$
\log\frac{|xy-z|}{6}
\geq-(1-|c|)\frac{24q^2}{5}
-|c|(2p+3q^2)>-\frac{19}{25},
$$
because $p^2+q^2\leq9/64$ gives
$24q^2/5\leq27/40<19/25$ and
$2p+3q^2\leq145/192-3(p-1/3)^2<19/25$.
Therefore
$$
|xy-z|>6e^{-19/25}>\frac{14}{5}.
$$
Permuting the coordinates gives the same bound for $yz-x$ and $zx-y$.

\emph{Step 4:} By Steps 1--3, $|x|,|y|,|z|>17/8$ and
$|xy-z|>\max\{|x|,|y|,14/5\}$, with analogous inequalities
obtained by permutation.
We propagate these comparisons along each outward branch.
At a later insertion $UV-W$, $W$ is a parent of the newer
trace among $U,V$. The comparison at the previous step therefore
gives $|W|<\max(|U|,|V|)$. Since $|U|,|V|>17/8$,
\begin{equation}
\label{eq:complex-trace-growth}
|UV-W|
\geq|U||V|-\max(|U|,|V|)
>\frac9{17}|U||V|
>\frac98\max(|U|,|V|).
\end{equation}
Thus $|UV-W|>\max\{|U|,|V|\}$, completing the induction.
The height-one and height-two bounds from Steps 1 and 3,
together with \eqref{eq:complex-trace-growth}, now give
\begin{equation}
\label{eq:complex-height-trace-bounds}
|x_w|>
\begin{cases}
17/8,&h=1,\\
\displaystyle\frac{14}{5}\left(\frac98\right)^{h-2},&h\geq2,
\end{cases}
\end{equation}
for every primitive class $w$ in an initial sector, where $h=h(w)$.
Indeed, heights add. If one parent has height one,
then \eqref{eq:complex-trace-growth} preserves the stated bound. If both parent heights
are at least two, then substituting their stated bounds gives
an extra factor
$
\frac9{17}\frac{14}{5}\left(\frac89\right)^2
>1.
$
Any stronger bounds inherited from earlier insertions only
improve this estimate.
This follows the induction scheme of
\cite[Lemma~2.1.1(2)]{Bowditch}.

\emph{Step 5:} We now convert the trace bounds into length bounds.
For the finitely many traces in $P_6$, Step 4 gives $|x_w|>2$
on a slightly larger open disk
containing $|t|\leq3/8$. Thus we can choose an analytic square
root of $x_w^2-4$, positive at $t=0$ \cite[Theorem~6.2, p.~100]{SteinShakarchi}, and define
$$
\lambda=\frac{x_w+\sqrt{x_w^2-4}}2.
$$
Here $\lambda(x_w-\lambda)=1$, so $\lambda$ never vanishes.
Moreover, $|\lambda|=1$ would give
$x_w=\lambda+\lambda^{-1}=\lambda+\overline{\lambda}=2\operatorname{Re}\lambda\in[-2,2]$, contradicting $|x_w|>2$.
At $t=0$, the modular trace satisfies $x_w(0)>2$, so $\lambda(0)>1$.
Since $|\lambda|\neq 1$, continuity gives $|\lambda|>1$
throughout the disk.
The logarithm theorem
\cite[Theorem~6.2, p.~100]{SteinShakarchi} gives an analytic length
$L_w=2\log\lambda$ that agrees with the real length at $t=0$.
Since $\operatorname{Re}L_w=2\log|\lambda|>0$ and
$$
|x_w|=|\lambda+\lambda^{-1}|\leq|\lambda|+|\lambda|^{-1}
=2\cosh\frac{\operatorname{Re}L_w}{2},
$$
\eqref{eq:complex-height-trace-bounds} gives
$\operatorname{Re}L_w\geq2\arccosh(|x_w|/2)>l_h$, where $h=h(w)$ and
\begin{equation}
\label{eq:complex-length-lower-bounds}
\begin{array}{c|rrrrrr}
h&1&2&3&4&5&6\\
\hline
l_h&7/10&17/10&2&23/10&13/5&14/5.
\end{array}
\end{equation}
By \eqref{eq:cosh-remainder} with $N=8$, we have
$2\cosh(l_1/2)<17/8$ and
$$
2\cosh(l_h/2)<\frac{14}{5}\left(\frac98\right)^{h-2}
$$
for $2\leq h\leq6$.
The nonvanishing lengths make the finite sum defining $F$
analytic on the larger disk.
\end{proof}

\begin{proposition}[Taylor remainder bound for the polygon area]
\label{prop:polygon-taylor-remainder}
For every function $F$ in
Proposition~\ref{prop:complex-three-eighths}, every integer $N\geq1$,
and $0<|t|<3/8$, one has
\begin{equation}
\label{eq:mean-square-taylor-tail}
\left|F(t)-\sum_{n=0}^{N-1}\frac{F^{(n)}(0)}{n!}t^n\right|
<\sqrt{21}\frac{(8|t|/3)^N}{\sqrt{1-(8|t|/3)^2}}.
\end{equation}
\end{proposition}
\begin{proof}
The idea is to control all remaining Taylor terms through the
circle average of $|F|^2$. Averaging cancels products of different
Taylor powers, leaving the sum of their squared sizes on the
circle (see Parseval's identity
\cite[Theorem~1.3(ii), p.~80]{SteinShakarchiFourier}).

We first bound this average using the known lengths at the
modular torus.
By Proposition~\ref{prop:complex-three-eighths}, each reciprocal
length is analytic on a neighborhood of $|t|\leq3/8$.
Averaging its real part around this circle therefore gives
its value at the center
(see \cite[Corollary~7.3, p.~103]{SteinShakarchi}),
\begin{equation}
\label{eq:Mean}
\frac1{2\pi}\int_0^{2\pi}
\operatorname{Re}\frac1{L_v((3/8)e^{i\theta})}d\theta
=\operatorname{Re}\frac1{L_v(0)} = \frac1{L_v(0)}.
\end{equation}
For each of the thirty-six terms $1/(L_uL_v)$ in
\eqref{eq:height-six-polygon-area}, order $u,v$ so that
$L_v(0)\geq L_u(0)$. The bounds
$|L_u|\geq\operatorname{Re}L_u>l_{h(u)}$ and
$\operatorname{Re}L_v>l_{h(v)}$ (see \eqref{eq:complex-length-lower-bounds}) imply, for every such pair,
$$
\frac{l_{h(u)}l_{h(v)}}{|L_uL_v|^2}
=
\frac{{l_{h(u)}^2}}{|L_u|^2}
\frac{l_{h(v)}}{\operatorname{Re}L_v}
\frac{\operatorname{Re}(1/L_v)}{l_{h(u)}}
<
\frac{\operatorname{Re}(1/L_v)}{l_{h(u)}}.
$$
Thus Cauchy--Schwarz gives
\begin{equation}\label{eq:BoundF2}
|F(t)|^2
\leq
\left(\sum\frac1{l_{h(u)}l_{h(v)}}\right)
\left(\sum\frac{l_{h(u)}l_{h(v)}}{|L_uL_v|^2}\right)<
\left(\sum\frac1{l_{h(u)}l_{h(v)}}\right)
\sum\frac{\operatorname{Re}(1/L_v)}{l_{h(u)}}=\frac{94260}{10829}
\sum\frac{\operatorname{Re}(1/L_v)}{l_{h(u)}},
\end{equation}
where each sum runs over the thirty-six polygon summands.

By \eqref{eq:Mean}, using
\eqref{eq:height-six-polygon-area} at the modular point and
the bounds in \eqref{eq:complex-length-lower-bounds},
the circle average of $\sum \operatorname{Re}(1/L_v)/l_{h(u)}$ is
$$
\sum\frac1{l_{h(u)}L_v(0)}
=6\left(
\frac{165}{91L(267)}+\frac{37}{34L(87)}
+\frac1{2L(39)}+\frac{10}{23L(102)}
\right)<\frac{12}{5}.
$$
Averaging the preceding bound \eqref{eq:BoundF2} for $|F|^2$ therefore yields
$$
\frac1{2\pi}\int_0^{2\pi}
\left|F\left(\frac38e^{i\theta}\right)\right|^2d\theta
<\frac{94260}{10829}\frac{12}{5}<21.
$$
Since $F$ is analytic beyond this circle, its Taylor series
converges uniformly there. Averaging its squared modulus
cancels the mixed terms (Parseval’s identity) and gives
$$
\sum_{n=0}^{\infty}
\left|\frac{F^{(n)}(0)}{n!}\right|^2
\left(\frac38\right)^{2n}<21.
$$
Cauchy--Schwarz and the geometric series now give
$$
\begin{aligned}
\left|F(t)-\sum_{n=0}^{N-1}\frac{F^{(n)}(0)}{n!}t^n\right|
&\leq\sum_{n=N}^{\infty}
\left|\frac{F^{(n)}(0)}{n!}\right||t|^n<\sqrt{21}
\left(\sum_{n=N}^{\infty}(8|t|/3)^{2n}\right)^{1/2}=\sqrt{21}
\frac{(8|t|/3)^N}{\sqrt{1-(8|t|/3)^2}}.
\end{aligned}
\qedhere
$$
\end{proof}

\section{Area comparison for systole at least \texorpdfstring{$7/5$}{7/5}}
\label{sec:large-systole}

Let $(x,y,z)$ be a reduced trace triple with
$\sys(X)=2\arccosh(x/2)\geq7/5$.
To apply \eqref{eq:area-comparison-split}, we show that
the increase in polygon area dominates the possible decrease
in omitted area. Let $T_8$ be the sum of the Taylor terms of degrees two
through eight in \eqref{eq:degree-eight-expansion}, so that
\begin{equation}
\label{eq:polynomial-remainder-split}
\A_6(X)-\A_6(\Xmod)=T_8+R_9.
\end{equation}
We bound $R_9$ from above in absolute value and $T_8$
from below, then estimate the change in omitted area.

\subsection{Bounds for the remainder $R_9$}
\label{sec:global-remainder-completion}

For the logarithmic coordinates $(u,v,w)$ in
\eqref{eq:shape-trace-parametrization}, set
\begin{equation}
\label{eq:t}
t=\max\{|u|,|v|,|w|\}.
\end{equation}
Recall that $p_2=u^2+v^2+w^2$ and $p_3=u^3+v^3+w^3$.
The relation $u+v+w=0$ gives
\begin{equation}
\label{eq:zero-sum-bounds}
\frac32t^2\leq p_2\leq2t^2,\qquad
|p_3|=3|uvw|\leq\frac34t^3\leq\frac{t}{2}p_2.
\end{equation}
We bound the terms of $R_9$ of degrees nine through nineteen
using Lemma~\ref{lem:taylor-coefficients}, and the remaining
tail using \eqref{eq:mean-square-taylor-tail} with $N=20$.

\begin{proposition}[Taylor remainder bounds]
\label{thm:global-taylor-remainder}
For every real triple $(u,v,w)$ with $u+v+w=0$, the remainder
beyond degree eight satisfies
$$
|R_9|<
\begin{cases}
\frac3{250}p_2,&0<t\leq\frac6{25},\\
\frac{11}{200}p_2,&\frac6{25}<t\leq\frac{21}{80}.
\end{cases}
$$
\end{proposition}

\begin{proof}
Apply \eqref{eq:mean-square-taylor-tail} with $N=20$ along
$(a,b,c)=(u,v,w)/t$ and divide by $p_2\geq3t^2/2$ from \eqref{eq:zero-sum-bounds} to obtain
$$\frac1{p_2}\left|\sum_{n=20}^{\infty}H_n\right|
<\frac{2\sqrt{21}}{3t^2}
\frac{(8t/3)^{20}}{\sqrt{1-(8t/3)^2}}.$$
For $9\leq n\leq19$, put $\epsilon=n\bmod2$ and
$m=(n-3\epsilon)/2$. The formula
\eqref{eq:invariant-homogeneous-form} gives
$$
\frac{|H_n|}{p_2}
\leq\frac23t^{n-2}
\sum_{k=0}^{\lfloor m/3\rfloor}
|c_{n,k}|2^{m-3k}\left(\frac34\right)^{\epsilon+2k}.
$$
This uses $p_2\leq2t^2$ and
$|p_3|\leq3t^3/4$ from \eqref{eq:zero-sum-bounds}.
Bound each $|c_{n,k}|$ by the larger absolute value of its two
endpoints in Lemma~\ref{lem:taylor-coefficients}.
The resulting upper bounds increase with $t$.
Evaluating them at $6/25$ and $21/80$ gives
$$
\frac1{p_2}\sum_{n=9}^{19}|H_n|<
\begin{cases}
1/400,&0<t\le 6/25,\\
1/200,&6/25<t\le 21/80,
\end{cases} \qquad \qquad
\frac1{p_2}\left|\sum_{n=20}^{\infty}H_n\right|
<
\begin{cases}
19/2000,&0<t\le 6/25,\\
1/20,& 6/25<t\le 21/80.
\end{cases}
$$
Adding the finite-sum and tail bounds proves the theorem.
\end{proof}

\subsection{The degree-eight Taylor polynomial}
\label{sec:invariant-reduction}
We now combine Lemma~\ref{lem:reduced-invariants}
with the coefficient bounds in
\eqref{eq:taylor-coefficient-bounds} to estimate $T_8$
from below.

\begin{lemma}[Bounds on the reduced region]
\label{lem:reduced-invariants}
For a nonmodular reduced triple,
$$
\frac{p_3}{p_2}<
\begin{cases}
7/60,&0<t<6/25,\\
1/120,&t\ge 6/25.
\end{cases}
$$
If $\sys(X)\geq7/5$, then 
$t<21/80$, and
$p_2<441/3200$.
\end{lemma}

\begin{proof}
Reducedness and $u+v+w=0$ give $u\leq v\leq w$, and
\begin{equation}\label{eq:ine}
    e^{2w}\leq e^{2u}+e^{2v}
\end{equation} 
If $p_3>0$, then
$(u,v,w)=(-t/2-d,-t/2+d,t)$ with $0\leq d<t/2$.
Hence, by \eqref{eq:ine},
$$
e^{3t}\leq2\cosh(2d)\leq2\cosh t,
$$
so $e^{4t}\leq e^{2t}+1$ and thus $t<1/4$.
Also
$
3t\leq\log2+\log\cosh(2d)\leq\log2+2d^2.
$
Since $p_2\leq2t^2$,
$$
\frac{p_3}{p_2}
=\frac{t}{2}-\frac{4td^2}{p_2}
\leq \frac{3t-2d^2}{6}
\le \frac{\log2}{6}<\frac7{60}.
$$
For $6/25\leq t<1/4$,
$$
\frac{p_3}{p_2}\le \frac{t}{2}-\frac{2d^2}{t}
\leq\frac t2-3+\frac{\log2}{t}
\leq\frac3{25}-3+\frac{25\log2}{6}
<\frac1{120}.
$$
If $p_3\leq0$, then both ratio bounds are immediate, and
$(u,v,w)=(-t,t/2-d,t/2+d)$ with $0\leq d\leq t/2$.
By \eqref{eq:ine}, $e^{2d}-e^{-2d}\leq e^{-3t}$, so $(e^{2d}+e^{-2d})^2
=4+(e^{2d}-e^{-2d})^2
\le 4+e^{-6t}$. Thus
$$
x=(e^{2u}+e^{2v}+e^{2w})e^u=e^{-3t}+e^{2d}+e^{-2d}
\leq e^{-3t}+\sqrt{4+e^{-6t}}.
$$
Combining with the systole assumption $x\geq2\cosh(7/10)$ gives
$$
e^{3t}\leq\frac{2x}{x^2-4}
\leq\frac{\cosh(7/10)}{\sinh^2(7/10)}
<e^{63/80}.
$$
The numerical comparisons follow from the Taylor bounds in
Appendix~\ref{app:series-estimates}.
Thus $t<21/80$ in both cases, and $p_2\leq2t^2$ finishes the proof.
\end{proof}
Recall from \eqref{eq:degree-eight-expansion} that $$T_8 =c_{2,0}p_2+c_{3,0}p_3+c_{4,0}p_2^2+c_{5,0}p_2p_3
+c_{6,0}p_2^3+c_{6,1}p_3^2+c_{7,0}p_2^2p_3+c_{8,0}p_2^4+c_{8,1}p_2p_3^2.$$
\begin{proposition}[Lower bounds for $T_8$]
\label{prop:global-polynomial}
For a nonmodular reduced triple with $\sys(X)\geq7/5$,
$$
T_8>
\begin{cases}
\frac{31}{1000}p_2,&0<t\leq\frac6{25},\\
\frac2{25}p_2,&\frac6{25}<t<\frac{21}{80}.
\end{cases}
$$
\end{proposition}

\begin{proof}
By Lemma~\ref{lem:reduced-invariants}, $p_2<1/7$ and
$p_3/p_2<7/60$. Combining these inequalities with the coefficient bounds
\eqref{eq:taylor-coefficient-bounds} gives
$c_{6,1}p_2+c_{8,1}p_2^2>0$, so the derivative of $T_8/p_2$
with respect to $p_3/p_2$ increases with this ratio.
Its value at $p_3/p_2=7/60$ is less than
$$
-\frac{692}{1000}+\frac{815}{1000}p_2
+\frac{277}{1000}p_2^2+2\frac7{60}\frac{6367}{1000}p_2<0.
$$
Thus $T_8/p_2$ decreases with $p_3/p_2$, so substituting an
upper bound for this ratio gives a lower bound for $T_8/p_2$. If $t\leq6/25$, then $p_2\leq72/625$.
Substituting $p_3/p_2=7/60$ and rounding the coefficient
bounds downward gives
$$
\frac{T_8}{p_2}>
\frac{17}{500}+\frac{19}{1000}p_2-\frac12p_2^2+p_2^3.
$$
This cubic is concave on $[0,72/625]$, and both endpoint
values exceed $31/1000$. If $t\geq6/25$, then substitute $p_3/p_2=1/120$ and discard
the positive terms. The coefficient bounds give
$$
\frac{T_8}{p_2}>
\frac{109}{1000}-\frac{33}{200}p_2-\frac8{25}p_2^2.
$$
The quadratic decreases on $[0,441/3200]$, and its value
at the right endpoint exceeds $2/25$.
\end{proof}

\subsection{Change in the omitted area}
\label{sec:omitted-area}

To pass from the polygon comparison to the full area
comparison, we must control the possible decrease in
the omitted area. The following estimate holds throughout
the reduced region, without any restriction on the systole.

\begin{proposition}
\label{prop:omitted-area-comparison}
If $X$ has reduced logarithmic coordinates $(u,v,w)$, then
$$
(\A-\A_6)(X)-(\A-\A_6)(\Xmod)\geq-\frac{p_2}{2000}.
$$
\end{proposition}
\begin{proof}
If $X=\Xmod$, the inequality is an equality. Assume $X\ne\Xmod$.
With the initial Farey triangle fixed, let $X(s)$ have logarithmic
coordinates $s(u,v,w)$ for $0\leq s\leq1$.
Then $X(0)=\Xmod$ and $X(1)=X$ (see Figure~\ref{fig:path}).
The logarithmic coordinates remain reduced along this segment:
indeed, $u\leq v\leq w$ and
$
e^{2(u-w)s}+e^{2(v-w)s}
\geq e^{2(u-w)}+e^{2(v-w)}\geq1.
$
Thus reducedness follows from \eqref{eq:reducedLog}.
Consequently, every outward Farey insertion along this segment
uses the larger trace root in \eqref{eq:2trace}.

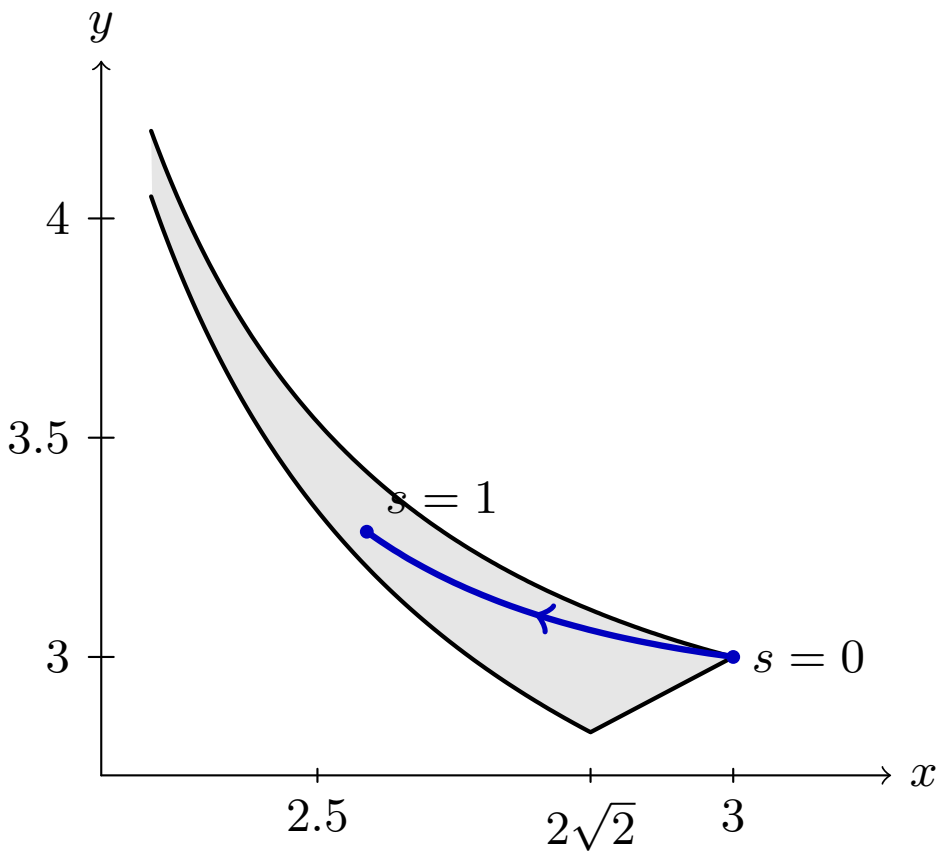
\begin{figure}[ht]
\centering
\begin{tikzpicture}[
  x=5.5cm,y=2.9cm,
  line cap=round,line join=round,
  font=\small
]

\def\xleft{2.30}
\pgfmathsetmacro{\xswitch}{2*sqrt(2)}

\fill[black!10]
  plot[domain=\xleft:3,samples=180]
    (\x,{\x/sqrt(\x-2)})
  -- (\xswitch,\xswitch)
  -- plot[domain=\xswitch:\xleft,samples=180]
    (\x,{2*\x/sqrt(\x*\x-4)})
  -- cycle;

\draw[thick,domain=\xleft:3,samples=180]
  plot (\x,{\x/sqrt(\x-2)});
\draw[thick] (\xswitch,\xswitch)--(3,3);
\draw[thick,domain=\xleft:\xswitch,samples=180]
  plot (\x,{2*\x/sqrt(\x*\x-4)});

\draw[->] (2.24,2.73)--(3.19,2.73) node[right] {$x$};
\draw[->] (2.24,2.73)--(2.24,4.36) node[above] {$y$};

\draw (\xswitch,2.715)--(\xswitch,2.745);
\node[below] at (\xswitch,2.715) {$2\sqrt2$};

\foreach \tick in {2.5,3}{
  \draw (\tick,2.715)--(\tick,2.745);
  \node[below] at (\tick,2.715) {$\tick$};
}

\foreach \tick in {3,3.5,4}{
  \draw (2.225,\tick)--(2.255,\tick);
  \node[left] at (2.225,\tick) {$\tick$};
}

\def\tracefactor#1{
  (exp(-2*(#1)/5)+exp((#1)/10)+exp(3*(#1)/10))
}

\draw[blue!75!black,very thick,
  postaction={decorate},
  decoration={markings,mark=at position 0.52 with {\arrow{>}}}]
  plot[variable=\s,domain=0:1,samples=60]
  ({exp(-\s/5)*\tracefactor{\s}},
   {exp(\s/20)*\tracefactor{\s}});

\fill[blue!75!black] (3,3) circle[radius=1.3pt]
  node[right,black] {$s=0$};

\fill[blue!75!black]
  ({exp(-0.2)*\tracefactor{1}},
   {exp(0.05)*\tracefactor{1}})
  circle[radius=1.3pt]
  node[above right,black] {$s=1$};

\end{tikzpicture}
\caption{The logarithmic segment $s(-1/5,1/20,3/20)$ for
$0\leq s\leq1$, shown in $(x,y)$ trace coordinates.}
\label{fig:path}
\end{figure}

The idea is to compare each omitted area term with its
tangent line at the modular point. We first bound the
length remainders, then use convexity of the added-area
function to bound the area remainders from below.
When summed over a finite Farey expansion, the linear
terms cancel by cyclic symmetry.

\medskip
\noindent\textit{Step 1: Upper bounds for the length remainders.}
For a primitive class $\gamma$ of sector height $h$, let
$L_\gamma(s)$ denote its length on $X(s)$.
We show by induction in $h$ that
\begin{equation}
\label{eq:length-tangent-remainder}
R_\gamma:=L_\gamma(1)-L_\gamma(0)-L_\gamma'(0)
\leq 5hp_2.
\end{equation}
Geometrically, this bounds how far the graph of $L_\gamma$
can lie above its tangent line at $s=0$.

Suppose first that $h=1$, and let $f(s)$ be the logarithm
of the trace of $\gamma$. By cyclically relabeling $u,v,w$,
we may take $\gamma$ to correspond to $u$. Then
\eqref{eq:shape-trace-parametrization} gives
$$
f(s)=us+\log\bigl(e^{2us}+e^{2vs}+e^{2ws}\bigr).
$$
With sums taken over cyclic permutations of $u,v,w$,
differentiation gives
\begin{equation}
\label{eq:f''}
f''(s)=4\frac{\sum_{\mathrm{cyclic}}(u-v)^2e^{2(u+v)s}}
{(e^{2us}+e^{2vs}+e^{2ws})^2}\leq8\sum_{\mathrm{cyclic}}u^2
\frac{e^{2us}(e^{2vs}+e^{2ws})}
{(e^{2us}+e^{2vs}+e^{2ws})^2}\leq2(u^2+v^2+w^2)=2p_2.
\end{equation}
The first inequality uses $(u-v)^2\leq2(u^2+v^2)$,
and the second follows because each fraction is at most $1/4$
by the AM-GM inequality. Integrating by parts and using \eqref{eq:f''}, we obtain
\begin{equation}
\label{eq:remainderf}
f(1)-f(0)-f'(0)
=\int_0^1(1-s)f''(s)\mathrm{d}s
\leq p_2.
\end{equation}
To pass from traces to lengths, write $L_\gamma=g\circ f$,
where $g(r)=2\arccosh(e^r/2)$.
Since $g$ is concave, its graph lies below its tangent line at $f(0)$, thus we have
$$
g(f(1))-g(f(0))
\leq g'(f(0))\bigl(f(1)-f(0)\bigr) = g'(\log3)\bigl(f(1)-f(0)\bigr).
$$
Subtracting the linear term at $s=0$ and using
\eqref{eq:remainderf} gives
$$
R_\gamma=g(f(1))-g(f(0))-g'(\log3)f'(0)\leq g'(\log3)\bigl(f(1)-f(0)-f'(0)\bigr)\leq\frac6{\sqrt5}p_2
\leq\frac{27}{10}p_2.
$$
This proves \eqref{eq:length-tangent-remainder} for $h=1$.

For the induction step, let $u_1,v_1$ be parents of heights
$m,n$ and put $H=m+n$. The key observation is that an upper
bound for the remainder of the child can be obtained from
upper bounds for the remainders of its parents.

By Proposition~\ref{prop:defect-convexity}, $\delta$ is convex,
so the child length $L_{u_1+v_1}=L_{u_1}+L_{v_1}-\delta$
is concave in its two parent lengths. Its graph lies below
its tangent plane at $p_0:=(L_{u_1}(0),L_{v_1}(0))$, giving
$$
L_{u_1+v_1}(1)-L_{u_1+v_1}(0)
\leq (1-\delta_1(p_0))\bigl(L_{u_1}(1)-L_{u_1}(0)\bigr)+(1-\delta_2(p_0))\bigl(L_{v_1}(1)-L_{v_1}(0)\bigr).
$$
Geometrically, the right-hand side is the corresponding
height change on the tangent plane.

On the other hand, differentiating the child length along
$X(s)$ at $s=0$ and applying the chain rule gives
$$
L_{u_1+v_1}'(0)
=(1-\delta_1(p_0))L_{u_1}'(0)
+(1-\delta_2(p_0))L_{v_1}'(0).
$$
Subtracting this identity from the preceding
inequality yields
$$
R_{u_1+v_1}
\leq(1-\delta_1(p_0))R_{u_1}+(1-\delta_2(p_0))R_{v_1}.
$$
Put $q=43/250$. At height two the parent traces are $3,3$ and
the child trace is $6$. Implicit differentiation of \eqref{eq:2trace}
gives $\partial T/\partial x_{u_1}=(3\cdot6-2\cdot3)/(2\cdot6-9)=4$.
Converting traces to lengths gives
$1-\delta_i(p_0)=4\sqrt5/\sqrt{32}$ for both parents.
For $H\geq3$, both parent lengths exceed $236/125$, and one exceeds
$7/2$ by \eqref{eq:modular-height-bound}. Hence
Proposition~\ref{prop:scalar-defect} and \eqref{eq:modular-height-bound} give
\begin{equation}
\label{eq:deficit-derivative-height-bound}
0<-\delta_i(p_0)<20q^H.
\end{equation}
Set $C_1=1$ and $C_H=(4\sqrt5/\sqrt{32})\prod_{j=3}^H(1+20q^j)$
for $H\geq2$. We claim $R_\gamma\leq(27/10)C_h h p_2$.
The height-one estimate proves the base case. At height $H\geq2$,
both coefficients in the recurrence are positive and at most
$C_H/C_{H-1}$. Since $C_h$ is increasing and $m+n=H$, induction gives
$$
R_{u_1+v_1}\leq\frac{C_H}{C_{H-1}}\frac{27}{10}C_{H-1}(m+n)p_2
=\frac{27}{10}C_H H p_2.
$$
Finally,
$C_H\leq(4\sqrt5/\sqrt{32})\exp(20q^3/(1-q))<9/5$,
which proves \eqref{eq:length-tangent-remainder}.

\medskip
\noindent\textit{Step 2: Lower bounds for the area remainders.} Fix parents $u_1,v_1$ of heights $m,n$ with $H=m+n\geq7$.
We use the length bounds from Step 1 to bound how far each
omitted area term $S_{X(s)}(u_1,v_1)$ at $s=1$ can lie below
its tangent line at $s=0$. 
Since every outward insertion uses the larger trace root,
we have
$$
S_{X(s)}(u_1,v_1)
=\mathcal D(L_{u_1}(s),L_{v_1}(s)).
$$
By Proposition~\ref{prop:defect-convexity}, $\mathcal D$ is
convex and decreasing in each parent length.
Its graph therefore lies above its tangent plane at $p_0=(L_{u_1}(0),L_{v_1}(0))$, giving
$$
S_X(u_1,v_1)-S_{\Xmod}(u_1,v_1)\geq
\mathcal D_1\bigl(L_{u_1}(1)-L_{u_1}(0)\bigr)
+\mathcal D_2\bigl(L_{v_1}(1)-L_{v_1}(0)\bigr),
$$
where $\mathcal D_1:=\frac{\partial\mathcal D}{\partial L_{u_1}}(p_0)$ and $\mathcal D_2:=\frac{\partial\mathcal D}{\partial L_{v_1}}(p_0)$. Using the chain rule, $\mathcal D_i<0$, and
\eqref{eq:length-tangent-remainder}, gives
$$
S_X(u_1,v_1)-S_{\Xmod}(u_1,v_1)
-\left.\frac{d}{ds}
S_{X(s)}(u_1,v_1)\right|_{s=0}\geq\mathcal D_1R_{u_1}+\mathcal D_2R_{v_1}\geq-5p_2
\left(m|\mathcal D_1|+n|\mathcal D_2|\right).
$$
We next bound $|\mathcal D_i|$. All lengths in the following
calculation are evaluated at the modular torus.
The hypotheses of Proposition~\ref{prop:scalar-defect}
were verified in Step 1 for every $H\geq3$.
Here one parent has height at least four, hence length
greater than $7$ by \eqref{eq:modular-height-bound}.
Using \eqref{eq:deficit-derivative-height-bound} and $H\geq7$,
we obtain
$$
1-\delta_i
<1+20\left(\frac{43}{250}\right)^H
\leq1+20\left(\frac{43}{250}\right)^7
<\frac43.
$$
Using $\partial L_{u_1+v_1}/\partial L_{u_1}=1-\delta_1$
and $\mathcal D_1<0$, the quotient rule in
\eqref{eq:length-deficit} gives
$$
|\mathcal D_1|
=\frac1{L_{u_1}L_{v_1}L_{u_1+v_1}}
\left(
-\delta_1+\frac{\delta}{L_{u_1}}
+\frac{\delta(1-\delta_1)}{L_{u_1+v_1}}
\right)<\frac{e^{-L_{u_1}-L_{v_1}}}
{L_{u_1}L_{v_1}L_{u_1+v_1}}
\left(20+\frac{11}{7/4}+\frac{11(4/3)}{49/4}\right)<\frac{28(43/250)^H}{(7/4)^3mnH}.
$$
Here we used Proposition~\ref{prop:scalar-defect},
$1-\delta_1<4/3$, and \eqref{eq:modular-height-bound}:
$L_{u_1}>7m/4$, $L_{v_1}>7n/4$,
$L_{u_1+v_1}>7H/4$, and
$e^{-L_{u_1}-L_{v_1}}<(43/250)^H$,
with $m,n\geq1$ and $H\geq7$.
The same bound holds for $|\mathcal D_2|$ by symmetry.

\medskip
\noindent\textit{Step 3: Cancelation of the linear terms and summation.} For each fixed $K>6$, the recurrence \eqref{eq:vieta} makes
the finitely many traces defining $P_K$ analytic. Since they
exceed $2$ at the modular point, their lengths and reciprocals
are analytic nearby. Thus Proposition~\ref{prop:farey-expansion}
and \eqref{eq:area-gain} imply that $\A_K$ and $\A_6$
are real analytic there.
By cyclic symmetry and Lemma~\ref{lem:symmetry-at-modular},
$$
\left.\frac{d}{ds}
(\A_K-\A_6)(X(s))\right|_{s=0}=0.
$$
Summing the inequalities from Step 2 over insertions of heights
seven through $K$, the linear terms cancel. Using
\eqref{eq:farey-tail}, the derivative bounds from Step 2, and
the height count \eqref{eq:farey-height-count}, we obtain
$$
\begin{aligned}
(\A_K-\A_6)(X)-(\A_K-\A_6)(\Xmod)&\geq-5p_2
\sum_{\substack{(u_1,v_1)\in\mathscr F\\7\leq h(u_1+v_1)\leq K}}
\left(m|\mathcal D_1|+n|\mathcal D_2|\right)\\
&\geq-\frac{420p_2}{(7/4)^3}\sum_{H\geq7}q^H
=-\frac{420q^7}{(7/4)^3(1-q)}p_2
>-\frac{p_2}{2000}.
\end{aligned}
$$
Indeed, $(m+n)/(mnH)=1/(mn)\leq1/(H-1)$, and at most
$3(H-1)$ insertions have height $H$.
Letting $K\to\infty$ and applying
Proposition~\ref{prop:farey-expansion} completes the proof.
\end{proof}

We can now conclude the comparison for a nonmodular torus with
$\sys(X)\geq7/5$. By Lemma~\ref{lem:reduced-invariants}, $t<21/80$.
Combining
\eqref{eq:polynomial-remainder-split} with
Propositions~\ref{prop:global-polynomial} and
\ref{thm:global-taylor-remainder} gives
$$
\A_6(X)-\A_6(\Xmod)>
\min\left\{
\frac{31}{1000}-\frac3{250},
\frac2{25}-\frac{11}{200}
\right\}p_2
=\frac{19}{1000}p_2.
$$
Together with Proposition~\ref{prop:omitted-area-comparison},
\eqref{eq:area-comparison-split} then yields
\begin{equation}
\label{eq:large-systole-comparison}
\A(X)-\A(\Xmod)>
\left(\frac{19}{1000}-\frac1{2000}\right)p_2
=\frac{37}{2000}p_2.
\end{equation}

\section{Area comparison for systole less than \texorpdfstring{$7/5$}{7/5}}
\label{sec:short-systole}

For $\sys(X)<7/5$, we bound $\A(X)$ from below using
an inscribed polygon whose vertices correspond to curves
obtained by twisting about a systole.

The following fan trace formula is a real specialization of
Bowditch's formula \cite[Section~5, before Lemma~5.4]{Bowditch};
see also \cite[Equation~(24)]{HuTanZhang2015}.
The same recurrence is used in \cite{DLN} to study
the corners of the stable-norm ball. For the reader's convenience, we include a short proof.

\begin{lemma}[Trace formula for a fan]
\label{lem:balanced-fan}
Let $\gamma$ be a primitive class with $\|\gamma\|_X=2a$.
There exist a Farey neighbor $\gamma'$ of $\gamma$ and a parameter
$\tau\in[0,1)$ such that, for every $n\in\Z$,
$$
x_{\gamma'+n\gamma}=2\coth a\cosh((n+\tau)a).
$$
\end{lemma}

\begin{proof}
Let $\gamma'$ be a Farey neighbor of $\gamma$.
The recurrence \eqref{eq:sector-trace-recursion} gives
$x_{\gamma'+n\gamma}=Ae^{na}+Be^{-na}$.
Substituting into the Markoff equation gives $AB=\coth^2 a$.
Since all traces are positive, we have $A,B>0$. Therefore,
$x_{\gamma'+n\gamma}=2\coth a\cosh((n+\tau)a)$,
where $\tau=\frac{1}{2a}\log\frac{A}{B}$.
Replacing $\gamma'$ by $\gamma'+k\gamma$ shifts $\tau$
by $k$, so we can arrange $\tau\in[0,1)$.
\end{proof}

\begin{remark}
The parameter $\tau$ can be chosen to be the
\emph{relative twist number} defined by Gaster \cite{Gaster2026}.
Let $p_l,p_r$ be the orthogonal projections of the cusp onto
the oriented geodesic $\gamma$ from its left and right sides,
and let $d\in[0,2a)$ be the positively oriented distance
from $p_l$ to $p_r$ along $\gamma$.
Cutting along $\gamma$ gives a pair of pants whose common
perpendicular between the two boundaries has feet antipodal
to the respective cusp projections.
Orient this perpendicular from right to left and, after
regluing, close it along the positive arc of length $d$
on $\gamma$. The resulting loop represents a Farey neighbor
$\gamma'$.
The classical length-twist relation
(see \cite[Equations~(2.1)-(2.2)]{BuserSemmler1988} and
\cite[Equation~(1.3) and proof of Lemma~4.4]{ParkerParkkonen1998})
gives
$
x_{\gamma'+n\gamma}=2\coth a\cosh(na+d/2).
$
Thus this choice of $\gamma'$ gives $\tau=d/(2a)$ in
Lemma~\ref{lem:balanced-fan}.
\end{remark}
To construct the inscribed polygon, let $\gamma$ be the homology
class of an oriented systole, so $a=\sys(X)/2< 7/10$, and choose
$\gamma'$ and $\tau$ as in Lemma~\ref{lem:balanced-fan}.
The preceding remark gives a geometric choice for which $\tau$
is the relative twist number of $\gamma$.
The classes $\gamma'+n\gamma$ form the fan based at $\gamma$,
as in Subsection~\ref{sec:finite}.
Write $L_n=\|\gamma'+n\gamma\|_X$ and
$v_n=(\gamma'+n\gamma)/L_n$.
For each $M\geq0$, the points $v_{-M-1},\ldots,v_M$, their negatives,
and $\pm\gamma/(2a)$ form a polygon inscribed in $\B_X$, which we call a \emph{fan polygon}.
By Lemma~\ref{lem:balanced-fan},
\begin{equation}
\label{eq:fan-length-function}
L_n=l_a((n+\tau)a),\text{ where }l_a(t):=2\operatorname{arccosh}(\coth a\cosh t).
\end{equation}
Differentiation in $t$ gives
\begin{equation}
\label{eq:fan-curvature-function}
l_a''(t)=\frac{2\cosh a\cosh t}{(1+\cosh^2a\sinh^2t)^{3/2}}>0.
\end{equation}

\begin{figure}[ht]
\centering
\begin{tikzpicture}[x=5cm,y=5cm,line cap=round]
\coordinate (O)   at (0,0);
\coordinate (S-)  at (-0.721348,0);
\coordinate (V-3) at (-0.595598,0.238239);
\coordinate (V-2) at (-0.503171,0.335447);
\coordinate (V-1) at (-0.223772,0.447544);
\coordinate (V0)  at ( 0.199150,0.398300);
\coordinate (V1)  at ( 0.421226,0.280817);
\coordinate (V2)  at ( 0.514163,0.205665);
\coordinate (S+)  at ( 0.721348,0);

\draw[gray!65,dashed] (S-)--(S+);
\foreach \p in {V-3,V-2,V-1,V0,V1,V2}
  \draw[gray!45,thin] (O)--(\p);

\draw[thick]                 (V-1)--(V0);
\draw[blue!70!black,thick]    (V-2)--(V-1) (V0)--(V1);
\draw[orange!85!black,thick]  (V-3)--(V-2) (V1)--(V2);
\draw[teal!80!black,thick]    (S-)--(V-3)  (V2)--(S+);

\foreach \p in {O,S-,V-3,V-2,V-1,V0,V1,V2,S+}
  \fill (\p) circle[radius=1pt];

\node[below left] at (S-) {$-\gamma/(2a)$};
\node[below right] at (S+) {$\gamma/(2a)$};
\foreach \n in {-3,-2,-1}
  \node[above left] at (V\n) {$v_{\n}$};
\foreach \n in {0,1,2}
  \node[above right] at (V\n) {$v_{\n}$};
\end{tikzpicture}
\caption{Half of the fan polygon for $M=2$.}
\label{fig:fan-edge-pairing}
\end{figure}
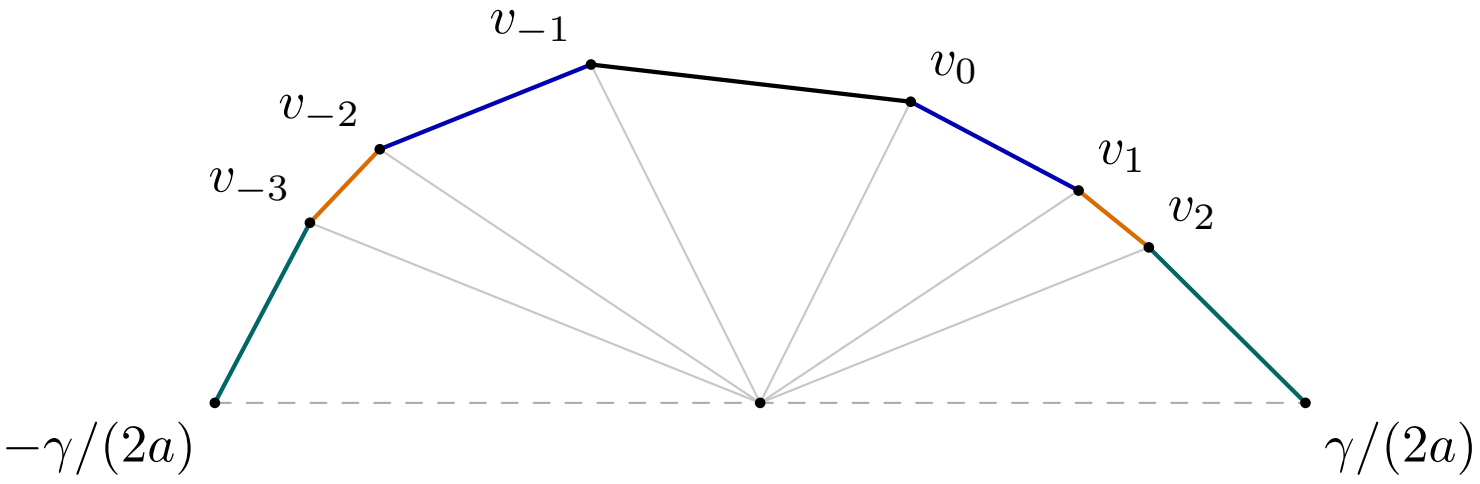

\begin{proposition}
[Short-systole estimate]
\label{prop:pure-cusp}
If $\sys(X)\leq7/5$, then $\A(X)>0.893$.
\end{proposition}

\begin{proof}
Use the fan polygon with $M=2$ (Figure~\ref{fig:fan-edge-pairing}).
List the lengths in order as $\lambda=(2a,L_{-3},\ldots,L_2)$,
indexed from $0$ to $6$. Consecutive vertices correspond to Farey neighbors.  By the determinant calculation in Subsection~\ref{sec:farey-area}, the triangles formed by the origin and two opposite edges have total area $1/(\lambda_i\lambda_{i+1})$. Thus $$ \A(X)\geq \mathcal A_{a,\tau}:=\sum_{i=0}^{6}\frac{1}{\lambda_i\lambda_{i+1}}, $$ with indices taken modulo $7$. By Lemma~\ref{lem:balanced-fan} and the evenness of $\cosh$, $\mathcal A_{a,\tau}=\mathcal A_{a,1-\tau}$, since replacing $\tau$ by $1-\tau$ interchanges $L_n$ and $L_{-n-1}$. It therefore suffices to bound $\mathcal A_{a,\tau}$ for $0\leq\tau\leq1/2$. Since $L_{-3},L_2\leq l_a(3a)$, $$ \mathcal A_{a,\tau}>\frac{1}{\lambda_0\lambda_1}+\frac{1}{\lambda_6\lambda_0} \geq\frac{1}{a l_a(3a)}.$$

First, suppose $0<a\leq9/40$. We show that the lower bound
$1/(a l_a(3a))$ decreases with $a$, so it suffices to evaluate
it at $a=9/40$.
Differentiating $a l_a(3a)$ in term of $a$ gives
$$
\frac{d}{da}(a l_a(3a))
=l_a(3a)+
\frac{2a(3\cosh a\sinh 3a-\cosh 3a/\sinh a)}
{\sqrt{1+\cosh^2a\sinh^23a}}
\geq l_a(3a)-\frac{2a}{\sinh a}
\geq l_a(3a)-2>0.
$$
The last inequality follows from
$\coth a\cosh(3a)\geq\sinh a+1/\sinh a\geq2$,
which gives $l_a(3a)\geq2\arccosh 2>2$.
By Appendix~\ref{app:fan-interval-checks},
$l_{9/40}(27/40)<49/10$. Therefore,
$$
\mathcal A_{a,\tau}>
\frac{1}{a l_a(3a)}
\geq\frac{1}{(9/40)l_{9/40}(27/40)}
>\frac{400}{441}>0.893.
$$

It remains to consider the rectangle
$[9/40,7/10]\times[0,1/2]$ in the $(a,\tau)$ plane.
The idea is to linearize the polygon area with respect to
the lengths and use their convexity to reduce the comparison
to the corners of smaller rectangles.

For positive numbers $x,y,p,q$, the AM-GM inequality gives
$\frac{pq}{xy}+\frac{x}{p}+\frac{y}{q}\geq3$, and hence
$$
\frac1{xy}\geq\frac{3-x/p-y/q}{pq}.
$$
The right-hand side is the first-order Taylor polynomial
of $1/(xy)$ at $(p,q)$.
Applying this inequality to each summand of
$\mathcal A_{a,\tau}$ gives
$\mathcal A_{a,\tau}\geq\Phi_r(\lambda)$, where
\begin{equation}
\label{eq:short-fan-tangent}
\Phi_r(\lambda):=\sum_{i=0}^{6}
\frac{3-\lambda_i/r_i-\lambda_{i+1}/r_{i+1}}
{r_i r_{i+1}}
\end{equation}
for any positive vector $r=(r_0,\ldots,r_6)$.
Thus $\Phi_r$ gives a lower bound for the polygon area,
with equality at $\lambda=r$.
For fixed $r$, it is a constant minus a positive linear
combination of the lengths, so the convexity of the lengths gives the concavity of this lower bound. We claim that each length $L_n$ is convex in $a$ and $\tau$
separately. Convexity in $\tau$ follows from
\eqref{eq:fan-curvature-function}. Since $l_a$ is even, write $L_n=l_a(ca)$ with
$c=|n+\tau|$. Differentiation of $l_a(t)$ in $a$ gives
$$
\partial_a l_a(t)
=-\frac{2}{\sinh a\sqrt{1+\sinh^2a\tanh^2t}},
$$
which is increasing in both $a>0$ and $t\geq0$.
Thus $\partial_a^2l_a(t)>0$ and
$\partial_a\partial_t l_a(t)\geq0$.
Together with \eqref{eq:fan-curvature-function}, this gives
$$
L_n''(a)=\partial_a^2l_a(ca)
+2c\partial_a\partial_t l_a(ca)
+c^2l''_a(ca)>0.
$$

Consequently, $\Phi_r(\lambda)$ is concave in $a$ and $\tau$
separately, so its minimum on any rectangle is attained
at one of the four corners. In
Appendix~\ref{app:fan-interval-checks}, we divide the remaining
region into six rectangles and choose a reference vector $r$
for each rectangle so that all four corner values of
$\Phi_r(\lambda)$ exceed $0.893$.
\end{proof}

Combining Proposition ~\ref{prop:pure-cusp} with
Proposition~\ref{prop:modular-upper-new} gives, for $\sys(X)<7/5$,
\begin{equation}
\label{eq:short-systole-comparison}
\A(X)-\A(\Xmod)>0.893-0.892
=0.001.
\end{equation}

\section{Proof of the main theorem}
\label{sec:completion}

We combine the two regional area comparisons to prove
Theorem~\ref{thm:global-area}.

\begin{proof}[Proof of Theorem~\ref{thm:global-area}]
If $X$ is nonmodular, then $p_2>0$, so the two regional comparisons
\eqref{eq:large-systole-comparison} and
\eqref{eq:short-systole-comparison} give $\A(X)>\A(\Xmod)$.
The counting asymptotic \eqref{eq:Counting} then gives
$N_{\Xmod}(L)<N_X(L)$ for all sufficiently large $L$.
\end{proof}
\section{Further questions and developments}
\label{sec:Further}

As one door closes, several others open. Having identified the unique minimizer of $\A$, we ask whether
the modular torus also plays an extremal role for the dual
norm-ball area and the Mahler product. We discuss their connections
to counting problems, how much geometric information they encode,
and how these questions extend to surfaces of higher complexity.

\subsection{Dual area and the Mahler product}
\begin{figure}[ht]
\centering
\begin{tikzpicture}[x=1.25cm,y=1.25cm,line cap=round,line join=round]
  \draw[->,black!35] (-2.25,0)--(2.25,0);
  \draw[->,black!35] (0,-2.25)--(0,2.25);

  \draw[thick,dashed] plot coordinates {
    (-1.600647,-0.324200) (-0.324200,-1.600647)
    (0.324200,-1.924847) (1.557457,-1.924847)
    (1.643837,-1.881657) (1.881657,-1.643837)
    (1.924847,-1.557457) (1.924847,-0.324200)
    (1.600647,0.324200) (0.324200,1.600647)
    (-0.324200,1.924847) (-1.557457,1.924847)
    (-1.643837,1.881657) (-1.881657,1.643837)
    (-1.924847,1.557457) (-1.924847,0.324200)
  } -- cycle;

  \fill[black!10] plot coordinates {
    (-0.567296,-0.283648) (-0.519522,-0.519522)
    (-0.283648,-0.567296) (-0.000000,-0.519522)
    (0.184940,-0.369881) (0.283648,-0.283648)
    (0.369881,-0.184940) (0.519522,0.000000)
    (0.567296,0.283648) (0.519522,0.519522)
    (0.283648,0.567296) (0.000000,0.519522)
    (-0.184940,0.369881) (-0.283648,0.283648)
    (-0.369881,0.184940) (-0.519522,-0.000000)
  } -- cycle;
  \draw[very thick] plot coordinates {
    (-0.567296,-0.283648) (-0.519522,-0.519522)
    (-0.283648,-0.567296) (-0.000000,-0.519522)
    (0.184940,-0.369881) (0.283648,-0.283648)
    (0.369881,-0.184940) (0.519522,0.000000)
    (0.567296,0.283648) (0.519522,0.519522)
    (0.283648,0.567296) (0.000000,0.519522)
    (-0.184940,0.369881) (-0.283648,0.283648)
    (-0.369881,0.184940) (-0.519522,-0.000000)
  } -- cycle;

  \draw[->,very thick] (0,0)--(1.924847,-0.940829)
    node[pos=1,right] {$\lambda$};
  \fill (1.924847,-0.940829) circle (1.25pt);

  \draw[dotted,thick] (-0.555797,-2.200000)--(1.594840,2.200000);
  \draw[dotted,thick] (-1.594840,-2.200000)--(0.555797,2.200000);

  \fill (0.519522,0) circle (1.2pt) node[right=1pt] {$v$};
  \fill (-0.519522,0) circle (1.2pt) node[left=1pt] {$-v$};

  \node[rotate=64,anchor=south] at (1.37,1.64)
    {$\langle \lambda,\cdot\rangle=1$};
  \node[rotate=64,anchor=north] at (-1.39,-1.66)
    {$\langle \lambda,\cdot\rangle=-1$};

  \node at (-0.0,0.20) {$\B_X$};
  \node at (-1.50,1.45) {$\B_X^*$};
\end{tikzpicture}
\caption{The unit ball $\B_X$ and its dual body $\B_X^*$, where $X$ is the modular torus.}
\label{fig:dual-introduction}
\end{figure}
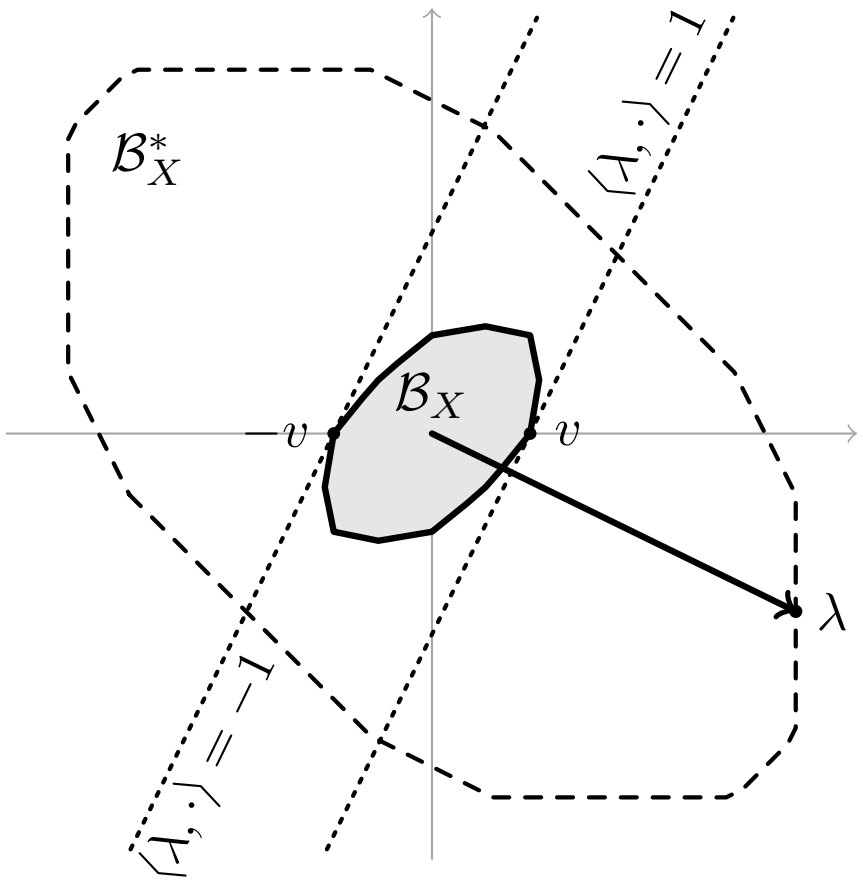

Using the standard inner product,
we identify the dual space $(\R^2)^*$ with $\R^2$. The dual norm and its unit ball
are defined by
$$
\|\lambda\|_{X,*}=\sup_{v\in\B_X}|\langle \lambda,v\rangle|,\qquad \B_X^*=\{\lambda\in\R^2:\|\lambda\|_{X,*}\leq1\}.
$$
See Figure~\ref{fig:dual-introduction}, reproduced from
\cite[Figure~3]{DLN}. For background on stable norms and their duals, see
\cite{Federer1974,BangertKatz}. 
Doan, Li, and Nguyen proved the identity
\cite[Theorem~1.3]{DLN}
$$
\mathcal A^*(X)
=4\sum_\gamma\ell_X(\gamma)\log\coth\frac{\ell_X(\gamma)}2,
$$
where $\A^*(X):=\Area(\B_X^*)$ and the sum runs over unoriented essential simple closed geodesics.
The \emph{Mahler product}
$$
\operatorname{Mah}(X)=\A(X)\A^*(X)
$$
is invariant under invertible linear changes of coordinates and
rescaling of the norm, and therefore measures the shape of the ball. The planar Mahler inequality \cite{Mahler,Reisner} and the
Blaschke--Santal\'o inequality \cite{MeyerPajor} give
$8\leq \operatorname{Mah}(X)\leq\pi^2$, with equality precisely for parallelograms
and ellipses, respectively. See
\cite{BoroczkyMakaiMeyerReisner,Ivaki} for planar stability
estimates and \cite{Schneider,FradeliziMeyerZvavitch} for background.
The lower bound is the planar case of the symmetric Mahler
conjecture on minimum volume products in arbitrary
dimension.\footnote{A recent preprint released by OpenAI
\cite{OpenAIMahler} reports a proof of the symmetric Mahler
conjecture in every dimension.} However, these bounds are strict in the family of hyperbolic once-punctured tori, since
$\B_X$ is strictly convex and has corners at rational directions
\cite{McShaneRivinTori,DLN}. In an earlier version of this paper, we proposed the following conjecture. Tan and Zhang subsequently reported a proof based on our method \cite{TanZhang26}. They also show that the Mahler
product tends to $8$ as $s_X\to0$.

\begin{conjecture}\label{conj:mahler-maximum}
Every complete finite-area hyperbolic once-punctured torus $X$ satisfies
$$
\operatorname{Mah}(X)\leq \operatorname{Mah}(\Xmod),
$$
with equality exactly when $X$ and $\Xmod$ are isometric.
\end{conjecture}
Together with Theorem~\ref{thm:global-area}, Conjecture \ref{conj:mahler-maximum} would give
$$
\A^*(X)
=\frac{\operatorname{Mah}(X)}{\A(X)}
\leq\frac{\operatorname{Mah}(\Xmod)}{\A(\Xmod)}
=\A^*(\Xmod),
$$
with strict inequality for every nonmodular torus, thus $\Xmod$
uniquely minimizes $\A$, $-\A^*$, and $-\operatorname{Mah}$.
The dual area also governs an intersection-counting problem. Let $\alpha,\beta$ range over unoriented essential simple closed
geodesics, and let $i(\alpha,\beta)$ denote their geometric
intersection number. For primitive homology vectors $(p,q)$
and $b$ representing them,
$i(\alpha,\beta)=|\langle(-q,p),b\rangle|$.
Thus, by continuity, the intersection bound below is equivalent
to $(-q,p)\in L\B_X^*$.
The rotation $(p,q)\mapsto(-q,p)$ preserves the integer lattice
and area, so the lattice argument used in \eqref{eq:Counting} gives
\begin{equation}\label{eq:ICounting}
    \#\{\alpha:i(\alpha,\beta)\leq L\ell_X(\beta)
          \text{ for every }\beta\}=\frac3{\pi^2}\A^*(X)L^2+O_X(L\log L).
\end{equation}
The modular torus would therefore have more curves satisfying this
intersection bound than each fixed nonmodular torus for all
sufficiently large $L$.
The two areas also govern lattice counting for the Thurston metric.
For the once-punctured torus, the stable norm gives the following
explicit consequence of the general lattice-counting theorem of
Gorodnik and Nevo \cite{GorodnikNevo}.

\begin{proposition}[Thurston lattice counting]\label{prop:thurston-counting}
Let $X,Y$ be complete finite-area hyperbolic once-punctured tori,
and let $\operatorname{Mod}(S)$ be the orientation-preserving
mapping class group. Set
$$
N_{X,Y}(R)=
\#\{\phi\in\operatorname{Mod}(S):
d_{\mathrm{Th}}(X,\phi Y)\leq R\}.
$$
Then
\begin{equation}\label{eq:thurston-torus-counting}
N_{X,Y}(R)=
\frac{6}{\pi^2}\A^*(X)\A(Y)e^{2R}
+o_{X,Y}(e^{2R}).
\end{equation}
In particular,
$$
N_{X,X}(R)\sim
\frac{6}{\pi^2}\operatorname{Mah}(X)e^{2R}.
$$
\end{proposition}
For fixed $X$, Theorem~\ref{thm:global-area} therefore gives
$N_{X,\Xmod}(R)<N_{X,Y}(R)$ for each fixed nonmodular $Y$
and all sufficiently large $R$.
When $X=Y$, Conjecture~\ref{conj:mahler-maximum} predicts that
the modular torus maximizes the leading coefficient.

\subsection{Rigidity}
The counting formulas \eqref{eq:Counting} and \eqref{eq:ICounting}
associate two leading coefficients to each torus. Numerical
computations suggest that these two coefficients together
determine its isometry class.
\begin{question}\label{conj:area-rigidity}
Is a complete finite-area hyperbolic once-punctured torus determined
up to isometry by the pair $(\A,\mathcal A^*)$?
\end{question}
To answer this question, it would suffice to show that, for every
$c>\A(\Xmod)$, the level set $\A=c$ in the reduced region is a single
arc along which $\mathcal A^*(X)$ is strictly monotone.
Geometrically, this would mean that the intersection counting
coefficient distinguishes tori with the same ordinary counting
coefficient. The Farey area expansion and the dual-area identity
above provide formulas for studying this monotonicity.
The main difficulty is to control the derivatives throughout
the reduced region, especially as $x\to2$, where the systole
tends to zero.

\subsection{The length threshold}
For each nonmodular torus $X$, define
$$
L_0(X)=\sup\{L\geq0:N_X(L)\leq N_{\Xmod}(L)\},
$$
which is finite by Theorem~\ref{thm:global-area}. While the leading
coefficients and error terms in simple-geodesic counting have been
extensively studied, the dependence of this threshold on $X$
appears to be unexplored. 
We outline a few observations below and leave the proofs to future work.

One can show that $L_0$ is lower semicontinuous and satisfies
$$
cp_2^{-1/2}\leq L_0(X)\leq Cp_2^{-1}\log(1/p_2)
$$
near the modular torus, for some universal constants $c,C>0$.
At the cusp, $L_0(X)\sim2\log(4/s_X)$ uniformly in the twist.
Thus $L_0$ diverges at both ends of moduli space and attains a
global minimum. Combining the fan construction of
Section~\ref{sec:short-systole} with lattice counting estimates
and finitely many trace comparisons gives
$$
\min_{X\ne\Xmod}L_0(X)
=\min_{a>0}2\arccosh\left(\coth a\cosh\frac{11a}{2}\right)
\approx5.642172.
$$
The minimizer is unique up to isometry, lies on the boundary $y=z$,
and has systole approximately $0.427218$. 

Near the modular torus, the area gap is comparable to $p_2$ by
\eqref{eq:large-systole-comparison}, real analyticity of $\A$, and
Lemma~\ref{lem:symmetry-at-modular}. Balancing this area increase
against the conjectural counting error of order $L^{1/2+\varepsilon}$
\cite{McShaneRivinTori,Risager2026} suggests a growth exponent
of $2/3$ in $1/p_2$, which is also supported by numerical experiments.

\begin{question}\label{qu:length-threshold}
Is $L_0(X)$ comparable to $p_2^{-2/3}$ near the modular torus?
\end{question}

\subsection{Higher complexity surfaces}
For a complete finite-area hyperbolic surface of type $(g,n)$,
put $D=6g-6+2n>0$. The analog of the norm-ball area is
the Mirzakhani function
$$
m(X)=\mu_{\mathrm{Th}}
\{\lambda\in\mathcal{ML}_{g,n}:\ell_X(\lambda)\leq1\}.
$$
Mirzakhani's counting theorem gives
$N_X(L)\sim c_{g,n}m(X)L^D$, where $c_{g,n}>0$ depends
only on the topological type \cite{MirzakhaniGrowth}. The length threshold also extends to this setting: whenever
$m(X)>m(Y)$, the quantity
$$
L_0(X,Y)=\sup\{L\geq0:N_X(L)\leq N_Y(L)\}
$$
is finite. It is natural to study its behavior as $X$ approaches
the level set $m(X)=m(Y)$, particularly when $Y$ minimizes the
Mirzakhani function.

The dual-area question requires a construction on measured
lamination space. On closed surfaces of higher genus,
separating curves are homologically trivial, so the homological
stable norm does not capture all simple curves.
Moreover, $\mathcal{ML}_{g,n}$ has no canonical global
vector-space structure on which to take a dual space.
The intersection-counting interpretation \eqref{eq:ICounting} leads to the set
$$
\{\lambda\in\mathcal{ML}_{g,n}:
i(\lambda,\mu)\leq\ell_X(\mu)
\text{ for every }\mu\in\mathcal{ML}_{g,n}\}.
$$
This is the unit ball considered by Rafi and Souto
\cite[Equation~(1.2)]{RafiSouto}.
Its Thurston volume, denoted by $m^*(X)$, appears in their lattice-counting theorem
for the Thurston metric on closed surfaces
\cite[Theorem~1.1]{RafiSouto}.
Erlandsson and Souto extend this lattice-counting theorem to
punctured surfaces of genus at least two
\cite[Theorem~12.6 and Exercise~12.6]{ErlandssonSoutoBook}.
Taking the same surface as the base point and orbit
representative gives a counting interpretation to
$m(X)m^*(X)$, extending the torus interpretation
in Proposition~\ref{prop:thurston-counting}.
This motivates studying the extrema of $m$, $m^*$, and $mm^*$.

\appendix
\section*{Appendix}
\addcontentsline{toc}{section}{Appendix}
\renewcommand{\thesubsection}{A\arabic{subsection}}
\renewcommand{\theHsubsection}{appendix.\arabic{subsection}}
\renewcommand{\theHsubsubsection}{\theHsubsection.\arabic{subsubsection}}
\numberwithin{theorem}{subsection}
\renewcommand{\theHtheorem}{\theHsubsection.\arabic{theorem}}
\subsection{Elementary series estimates}
\label{app:series-estimates}

For a nonnegative integer $N$ and $0\leq t<N+2$,
\begin{equation}
\label{eq:exp-remainder}
0\leq e^t-\sum_{j=0}^{N}\frac{t^j}{j!}
\leq\frac{t^{N+1}}{(N+1)!}\frac1{1-t/(N+2)}.
\end{equation}
Indeed, from the first omitted term onward, the ratio of
successive terms is at most $t/(N+2)$, so the remainder
is bounded by a geometric series.

The same argument applied to the even terms gives, for real $t$
with $t^2<(2N+3)(2N+4)$,
\begin{equation}
\label{eq:cosh-remainder}
0\leq\cosh t-\sum_{j=0}^{N}\frac{t^{2j}}{(2j)!}
\leq\frac{t^{2N+2}}{(2N+2)!}
\frac1{1-t^2/((2N+3)(2N+4))}.
\end{equation}
For example, $N=8$ gives $\cosh(118/125)<37/25$,
so $2\arccosh(3/2)>236/125$.

To bound the fan lengths at the corners of the rectangles
in Appendix~\ref{app:fan-interval-checks}, put
$$
\begin{aligned}
C(x)&=\sum_{j=0}^{12}\frac{x^{2j}}{(2j)!},&
S(x)&=\sum_{j=0}^{12}\frac{x^{2j+1}}{(2j+1)!},\\
C^+(x)&=C(x)+\frac{2x^{26}}{26!},&
S^+(x)&=S(x)+\frac{2x^{27}}{27!}.
\end{aligned}
$$
For $0\leq x\leq5$, we have
\begin{equation}
\label{eq:fan-series-bounds}
C(x)\leq\cosh x\leq C^+(x),\qquad
S(x)\leq\sinh x\leq S^+(x).
\end{equation}
Indeed, from the first omitted term onward, the ratios of
successive terms are at most $25/(27\cdot28)$ and
$25/(28\cdot29)$, respectively. Both are less than $1/2$,
so twice the first omitted term bounds each remainder.

For $v\geq1$, put $u=(v-1)/(v+1)$. The logarithm series
\cite[equation~(4.6.4)]{DLMF} gives
\begin{equation}
\label{eq:log-remainder}
0\leq\log v-2\sum_{j=0}^{N}\frac{u^{2j+1}}{2j+1}
\leq\frac{2u^{2N+3}}{(2N+3)(1-u^2)}.
\end{equation}
The upper bound follows by replacing each omitted denominator
by $2N+3$ and summing the resulting geometric series.
For $x\geq1$, write $x=2^kv$ with $k$ a nonnegative integer
and $1\leq v<2$. Applying \eqref{eq:log-remainder}
at $v$ and $2$ bounds $\log x=k\log2+\log v$.

\subsection{Taylor coefficients of the polygon area}
\label{app:taylor-coefficients}

For each trace $T$ appearing in the polygon formula
\eqref{eq:height-six-polygon-area} at the modular torus,
put $D=10^{100}$ and define
$$
K_T=\max\{k\in\Z_{\geq0}:k^2\leq D^2(T^2-4)\}.
$$
Then
$$
\frac{K_T}{D}\leq\sqrt{T^2-4}
\leq\frac{K_T+1}{D}.
$$
Substituting these endpoints into
$$
L(T)=2\log\frac{T+\sqrt{T^2-4}}2
$$
and applying \eqref{eq:log-remainder} with $N=99$
gives rational bounds for $L(T)$.
Throughout the calculations, we use rational interval
arithmetic, rounding the lower endpoint down and the
upper endpoint up to multiples of $1/D$ after each
arithmetic operation.

\begin{lemma}[Taylor coefficient bounds]
\label{lem:taylor-coefficients}
In the following table, $(a,b)$ means $a<1000c_{n,k}<b$,
and a dash indicates that the coefficient does not occur.
\begingroup
\footnotesize
\setlength{\arraycolsep}{2pt}
\begin{equation}
\label{eq:taylor-coefficient-bounds}
\begin{array}{r|rrrr}
n&k=0&k=1&k=2&k=3\\
\hline
2&(115,116)&\text{--}&\text{--}&\text{--}\\
3&(-694,-692)&\text{--}&\text{--}&\text{--}\\
4&(-162,-161)&\text{--}&\text{--}&\text{--}\\
5&(812,815)&\text{--}&\text{--}&\text{--}\\
6&(-314,-312)&(6354,6367)&\text{--}&\text{--}\\
7&(270,277)&\text{--}&\text{--}&\text{--}\\
8&(1118,1128)&(-15077,-14964)&\text{--}&\text{--}\\
9&(2407,2408)&(-37499,-37498)&\text{--}&\text{--}\\
10&(-1373,-1372)&(14063,14064)&\text{--}&\text{--}\\
11&(-13233,-13232)&(135121,135122)&\text{--}&\text{--}\\
12&(985,986)&(-39829,-39828)&(286516,286517)&\text{--}\\
13&(22984,22985)&(-201453,-201452)&\text{--}&\text{--}\\
14&(-1948,-1947)&(185062,185063)&(-1374518,-1374517)&\text{--}\\
15&(-20400,-20399)&(405076,405077)&(-1909443,-1909442)&\text{--}\\
16&(6289,6290)&(-450043,-450042)&(3030012,3030013)&\text{--}\\
17&(31287,31288)&(-1786116,-1786115)&(11542319,11542320)&\text{--}\\
18&(-12548,-12547)&(721576,721577)&(-6517347,-6517346)&(14598450,14598451)\\
19&(-111754,-111753)&(5301317,5301318)&(-32106332,-32106331)&\text{--}\\
\end{array}
\end{equation}
\endgroup
\end{lemma}

\begin{proof}
For each of the four directions in
Lemma~\ref{lem:four-directions}, we expand the initial traces
using \eqref{eq:initial-trace-cosh-form}.
For each permutation of $(x,y,z)$, the remaining traces
are obtained from \eqref{eq:sector-trace-recursion}
and $T_*=T_1T_2-x$. All trace coefficients are rational.

For a trace series $x(t)=\sum_{j\geq0}x_jt^j$, let
$s_j,v_j,l_j,f_j$ be the Taylor coefficients of
$\sqrt{x(t)^2-4}$, its reciprocal, $L(x(t))$,
and $1/L(x(t))$, respectively.
Their constant terms are
$$
s_0=\sqrt{x_0^2-4},\qquad
v_0=\frac1{s_0},\qquad
l_0=L(x_0),\qquad
f_0=\frac1{l_0}.
$$
Squaring the first series and using the reciprocal
relation gives, for $1\leq j\leq19$,
$$
s_j=
\frac{\displaystyle\sum_{i=0}^jx_ix_{j-i}
-\displaystyle\sum_{i=1}^{j-1}s_is_{j-i}}{2s_0},\qquad
v_j=-\frac1{s_0}\sum_{i=1}^js_iv_{j-i}.
$$
The chain rule
$(L(x(t)))'=2x'(t)/\sqrt{x(t)^2-4}$
and the reciprocal relation give
$$
l_j=\frac2j\sum_{i=1}^ji x_iv_{j-i},\qquad
f_j=-\frac1{l_0}\sum_{i=1}^jl_if_{j-i}.
$$

Substituting the reciprocal length series into
\eqref{eq:height-six-polygon-area} gives interval bounds
for $H_n(1,-s,s-1)$ for $2\leq n\leq19$.
For each degree $n$, dividing by $p_2(s)^m p_3(s)^\epsilon$
as in \eqref{eq:one-variable-coefficient-polynomial}
and multiplying the resulting vector by the inverse of
the rational Vandermonde matrix in
Lemma~\ref{lem:four-directions} gives intervals strictly
inside those in \eqref{eq:taylor-coefficient-bounds}.
\end{proof}

\subsection{Bounds for the fan polygon}
\label{app:fan-interval-checks}

Using \eqref{eq:fan-series-bounds}, the inequality
$$
S(9/40)C(49/20)>C^+(9/40)C^+(27/40)
$$
gives $l_{9/40}(27/40)<49/10$.

For the remaining bounds, divide the rectangle
$[9/40,7/10]\times[0,1/2]$ using the endpoints
$$
\begin{aligned}
(a_0,a_1,a_2,a_3)&=(9/40,11/25,3/5,7/10),\\
(\tau_0,\tau_1,\tau_2)&=(0,1/4,1/2).
\end{aligned}
$$
At each corner $(a,\tau)$, put
$u(a,\tau)=(2a,U_{-3},\ldots,U_2)$,
where $U_n$ is the least positive multiple of $10^{-4}$
not exceeding $10$ for which
$$
S(a)C(U_n/2)>C^+(a)C^+(|(n+\tau)a|).
$$
Such a multiple exists since
$$
S(9/40)C(5)>C^+(7/10)C^+(21/10).
$$
Indeed, $9/40\leq a\leq7/10$ and $|(n+\tau)a|\leq21/10$.
By \eqref{eq:fan-series-bounds} and
\eqref{eq:fan-length-function}, we have $U_n>L_n$.

For each rectangle
$[a_i,a_{i+1}]\times[\tau_j,\tau_{j+1}]$, choose
$$
r=\frac{u(a_{i+1},\tau_j)+u(a_{i+1},\tau_{j+1})}{2}.
$$
Since $\Phi_r$ decreases in each component,
at every corner we have
$$
\Phi_r(\lambda(a,\tau))\geq\Phi_r(u(a,\tau)).
$$
Each entry in the following table is a strict lower bound
for the minimum of $1000\Phi_r(u(a,\tau))$ over the four
corners of the corresponding rectangle.
$$
\begin{array}{c|rr}
[a_i,a_{i+1}] & [0,1/4] & [1/4,1/2] \\ \hline
{[9/40,11/25]} & 898 & 899 \\
{[11/25,3/5]} & 898 & 899 \\
{[3/5,7/10]} & 894 & 894
\end{array}
$$
All comparisons involve only rational numbers.

\bigskip
\noindent
\begin{minipage}{\textwidth}
\small
\textsc{Phuc Thinh Dang}\par
Vietnam National University, Ho Chi Minh City, Vietnam\par
\textit{Email address:} 
\href{mailto:dpthinhmaths@gmail.com}{\nolinkurl{dpthinhmaths@gmail.com}}
\end{minipage}

\medskip
\noindent
\begin{minipage}{\textwidth}
\small
\textsc{Trong Toan Dao}\par
National University of Singapore, Singapore \par
\textit{Email address:}
\href{mailto:daotrongtoan.dtt4@gmail.com}{\nolinkurl{daotrongtoan.dtt4@gmail.com}} and \href{mailto:daotrongtoan@u.nus.edu}{\nolinkurl{daotrongtoan@u.nus.edu}}
\end{minipage}

\medskip
\noindent
\begin{minipage}{\textwidth}
\small
\textsc{Nhat Minh Doan}\par
Institute of Mathematics, Vietnam Academy of Science and Technology,
Hanoi, Vietnam\par
\textit{Email address:}
\href{mailto:dnminh@math.ac.vn}{\nolinkurl{dnminh@math.ac.vn}}\par
\textit{URL:}
\href{https://minhmath.github.io}{\nolinkurl{https://minhmath.github.io}}
\end{minipage}
\end{document}